\documentclass[12pt]{amsart}

\usepackage{mathrsfs, amssymb,amsthm, amsfonts, amsmath}
\usepackage[all]{xy}
\usepackage{upgreek}
\usepackage{amsmath}
\usepackage{hyperref}
\usepackage{tikz-cd}

\newcounter{cequation}[section]

\newtheorem{theorem}[cequation]{Theorem}
\newtheorem*{theorem*}{Theorem}
\newtheorem{lemma}[cequation]{Lemma}
\newtheorem{corollary}[cequation]{Corollary}

\newtheorem{proposition}[cequation]{Proposition}

\theoremstyle{definition}
\newtheorem{example}[cequation]{Example}
\newtheorem{definition}[cequation]{Definition}
\newtheorem*{definition*}{Definition}

\theoremstyle{remark}
\newtheorem{remark}[cequation]{Remark}

\makeatletter\@addtoreset{equation}{section}
\makeatother

\renewcommand\labelenumi{(\arabic{enumi})}

\newcommand{\CC}{\mathbb{C}}

\newcommand{\QQ}{\mathbb{Q}}
\newcommand{\ZZ}{\mathbb{Z}}
\newcommand{\PP}{\mathbb{P}}
\newcommand{\KK}{\mathbb{K}}
\newcommand{\LL}{\mathbb{L}}
\newcommand{\MM}{\mathbb{M}}

\newcommand{\SSS}{\mathfrak{S}}
\newcommand{\AAA}{\mathfrak{A}}

\newcommand{\mumu}{{\boldsymbol{\mu}}}

\newcommand{\Aut}{\operatorname{Aut}}
\newcommand{\Bir}{\operatorname{Bir}}

\newcommand{\GL}{\operatorname{GL}}
\newcommand{\Gal}{\operatorname{Gal}}
\newcommand{\DD}{\operatorname{D}}

\newcommand{\rk}{\operatorname{rk}}

\newcommand{\Pic}{\operatorname{Pic}}
\newcommand{\rkPic}{\rk\Pic}

\def \ge {\geqslant}
\def \le {\leqslant}

\DeclareMathAlphabet{\mathboondox}{U}{BOONDOX-calo}{m}{n}
\newcommand{\calx}{\mathboondox{x}}
\newcommand{\caly}{\mathboondox{y}}
\newcommand{\cals}{\mathboondox{s}}

\newcommand{\comm}[1]{}

\makeatletter

\newcommand*{\rom}[1]{\expandafter\@slowromancap\romannumeral #1@}
\makeatother

\date{}

\title{Birational automorphisms of del Pezzo surfaces without points}

\author{Constantin Shramov}
\author{Andrey Trepalin}
\author{Anastasia Vikulova}

\address{\emph{Constantin Shramov}
\newline
\textnormal{Steklov Mathematical Institute of RAS,
8 Gubkina street, Moscow 119333, Russia.}
\newline
\textnormal{HSE University, Russian Federation,
Laboratory of Algebraic Geometry, 6 Usacheva str., Moscow, 119048, Russia.}
\newline
\textnormal{\texttt{costya.shramov@gmail.com}}}

\address{\emph{Andrey Trepalin}
\newline
\textnormal{Steklov Mathematical Institute of RAS,
8 Gubkina street, Moscow 119333, Russia.}
\newline
\textnormal{HSE University, Russian Federation,
Laboratory of Algebraic Geometry, 6 Usacheva str., Moscow, 119048, Russia.}
\newline
\textnormal{\texttt{trepalin@mccme.ru}}}

\address{\emph{Anastasia Vikulova}
\newline
\textnormal{University of Basel, Department of Mathematics and Computer Science, Spiegelgasse
1, Basel 4051, Switzerland.
}
\newline
\textnormal{\texttt{vikulovaav@gmail.com}}}

\begin{document}

\begin{abstract}
We study birational automorphism groups of del Pezzo surfaces without points
over the field of definition, and
estimate their Jordan constants.
\end{abstract}

\maketitle
\tableofcontents

\section{Introduction}

For a given group, the following invariant provides a measure of complexity of its finite subgroups.
\begin{definition}[{see \cite[Definition~2.1]{Popov},
\cite[Definition~1]{Popov14}}]
\label{definition:Jordan}
A group~$\Gamma$ is called \emph{Jordan}
(alternatively, one says that $\Gamma$ has \emph{Jordan property}),
if there exists a constant $J$ such that any finite
subgroup of $\Gamma$
contains a normal abelian subgroup of index at most~$J$.
If $\Gamma$ is Jordan, we call the minimal such constant $J$
the \emph{Jordan constant} of $\Gamma$ and denote it by~$J(\Gamma)$.
\end{definition}

In particular, one has~$J(\Gamma) = 1$, if and only if any finite subgroup of $\Gamma$ is abelian. 

It is interesting to explore the behavior of the Jordan constant for groups of geometric origin.
The following result was proved in \cite[Theorem~1.9]{Yasinsky}.

\begin{theorem}
\label{theorem:Egor}
The Jordan constant of the birational automorphism group of
the projective plane over an algebraically closed
field of characteristic zero equals~$7200$.
\end{theorem}

A generalization of Theorem~\ref{theorem:Egor} for an arbitrary field of characteristic zero
was obtained in~\cite{Zaitsev}.

\begin{theorem}
\label{theorem:Zaitsev}
The Jordan constant of the birational automorphism group of
the projective plane over a field of characteristic zero can attain the values~$7200$,
$168$, and~$120$.
\end{theorem}

On the other hand, there exists an analog of Theorem~\ref{theorem:Egor} for non-trivial forms of $\PP^2$.
Given a variety $X$, by $\Bir(X)$ we will denote the group
of birational automorphisms of~$X$.

\begin{theorem}[{see \cite[Theorem~1.2(ii)]{Shramov-SB} and \cite{Shramov-SB-short}}]
\label{theorem:SB}
Let $\KK$ be a field of characteristic zero, and let $S$ be a del Pezzo
surface of degree $9$ over $\KK$. Suppose that~\mbox{$S(\KK)=\varnothing$}.
Then $J(\Bir(S))\le 3$. Furthermore, the latter bound is attained
over a suitable field~$\KK$.
\end{theorem}

Theorems~\ref{theorem:Egor} and~\ref{theorem:SB} show
that the absence of points over the base field imposes
strong restrictions on the birational automorphism group
of a surface, at least in the case of forms of~$\PP^2$.
As for other del Pezzo surfaces, the following results are known.

\begin{theorem}[{\cite[Theorem~1.4]{Shramov-Cubics}}]
\label{theorem:cubics}
Let $\KK$ be a field of characteristic zero, and let~\mbox{$S\subset\PP^3$}
be a smooth cubic surface over $\KK$.
Suppose that $S(\KK)=\varnothing$.
Then the group~\mbox{$\Aut(S)$} is abelian, and $J(\Bir(S))\le 3$.
Furthermore, the latter bound is attained
over a suitable field~$\KK$.
\end{theorem}

\begin{theorem}[{see \cite[Theorem~1.7]{ShramovVikulova}}]
\label{theorem:previous}
Let $\KK$ be a field of characteristic zero, and let~$S$ be a del Pezzo
surface of degree $d$ over $\KK$. Suppose that $S(\KK)=\varnothing$.
The following assertions hold.
\begin{itemize}
\item[(i)] If $d=2$, then $J(\Aut(S))\le 168$.

\item[(ii)] If $d=4$, then $J(\Aut(S))\le 2$.

\item[(iii)] If $d=6$, then $J(\Aut(S))\le 4$.

\item[(iv)] If $d=8$, then $J(\Aut(S))\le 7200$.
\end{itemize}
Furthermore, each of the above bounds is attained
over a suitable field $\KK$.
\end{theorem}

\begin{remark}
Recall that a del Pezzo surface of degree $1$, $5$, or $7$
always has a point over the base field
(see Theorem~\ref{theorem:dP-with-points} below).
\end{remark}

The first goal of this paper is to study birational
automorphism groups of del Pezzo surfaces of Picard rank~$1$ without points
over fields of characteristic
zero, and to bound their Jordan constants.
We prove the following theorem.

\begin{theorem}
\label{theorem:main}
Let $\KK$ be a field of characteristic zero, and let $S$ be a del Pezzo
surface of degree $d$ over $\KK$ such that $\rkPic(S)=1$. Suppose that $S(\KK)=\varnothing$.
The following assertions hold.
\begin{itemize}
\item[(i)] If $d=2$, then $J(\Bir(S))\le 168$.

\item[(ii)] If $d=3$, then the group $\Bir(S)$ is abelian.

\item[(iii)] If $d=4$, then $J(\Bir(S))\le 2$.

\item[(iv)] If $d=6$, then $J(\Bir(S))\le 3$.

\item[(v)] If $d=8$, then $J(\Bir(S))\le 120$.
\end{itemize}
Furthermore, each of the above bounds is attained
over a suitable field $\KK$.
\end{theorem}

Theorem~\ref{theorem:main}(v) turns out to be
a particular case of a more general assertion, which also provides a partial analog
of Theorem~\ref{theorem:Zaitsev}.

\begin{theorem}\label{theorem:main-2}
Let $\KK$ be a field of characteristic zero, and let $S$ be a smooth projective geometrically rational
surface over~$\KK$. Suppose that $S(\KK)=\varnothing$.
The following assertions hold.
\begin{itemize}
\item[(i)] One has either $J(\Bir(S))\in\{7200, 168\}$, or $J(\Bir(S)) \le 120$.

\item[(ii)] One has $J(\Bir(S))=7200$ if and only if
$S$ is birational to a product $C\times C$, where~$C$ is a conic with an action of the group~$\AAA_5$.

\item[(iii)] One has $J(\Bir(S))=168$ if and only if
$S$ is birational to a del Pezzo surface $T$ of degree~$2$ such that~\mbox{$\rkPic(T)=1$} and $\mathrm{PSL}_2(\mathbf{F}_7)\subset\Aut(T)$.
\end{itemize}
\end{theorem}

\smallskip
The plan of the paper is as follows.
In Section~\ref{section:preliminaries} we collect some useful auxiliary facts.
In Sections~\ref{section:dP4-Pic} and \ref{section:dP6-Pic}
we prove auxiliary lemmas concerning del Pezzo surfaces of degrees~$4$ and~$6$,
respectively, which we need in Sections~\ref{section:dP4} and~\ref{section:dP6}.
In Sections~\ref{section:dP4} and~\ref{section:dP6}
we estimate the Jordan constants for birational automorphism
groups of del Pezzo surfaces of degrees~$4$ and~$6$,
respectively.
In Section~\ref{section:CB} we study Jordan constants for groups acting on conic bundles.
In Section~\ref{section:dP8} we discuss birational models of del Pezzo surfaces of degree $8$,
and estimate Jordan constants of (biregular) automorphism groups of such surfaces.
Finally, in Section~\ref{section:proof} we
collect some additional auxiliary facts concerning del Pezzo surfaces of degree~$2$, and
complete the proofs of Theorems~\ref{theorem:main} and~\ref{theorem:main-2}.

\smallskip
\textbf{Notation and conventions.}
We denote by $\mumu_n$ the cyclic group of order $n$,
by $\SSS_n$ the symmetric group on $n$ letters,
and by $\AAA_n$ the alternating group on $n$ letters.
For $n\ge 2$, by~$\DD_{2n}$ we denote the dihedral group of order~$2n$;
in particular, one has $\DD_4\cong\mumu_2^2$.

Given a field $\KK$, we denote by $\bar{\KK}$ its algebraic closure.
For a variety $X$ defined over $\KK$, we denote by $X_{\bar{\KK}}$
its scalar extension to~$\bar{\KK}$. Given a finite field extension~\mbox{$\KK \subset \LL$} and a scheme $X$ over $\LL$, we denote by  $\mathrm{R}_{\LL/\KK}(X)$  its Weil restriction of scalars.

By a point of degree $d$ on a variety defined over some field $\KK$ we mean a closed point whose
residue field is an extension of~$\KK$ of degree~$d$; a $\KK$-point is a point of degree~$1$.

A del Pezzo surface is a smooth surface with an ample anticanonical class.
For a del Pezzo surface $S$, by its degree we mean its (anti)canonical degree~$K_S^2$.
A surjective morphism $\phi\colon S\to C$ from a smooth geometrically irreducible projective surface
to a smooth curve
is called a conic bundle if the fiber of $\phi$
over the scheme-theoretic generic point of $C$ is  smooth
and geometrically  irreducible, and the anticanonical line
bundle~$\omega^{-1}_S$ is very ample over $C$.

\medskip
\textbf{Acknowledgements.}
The work of Constantin Shramov and Andrey Trepalin was performed
at the Steklov International Mathematical Center and supported by the Ministry of Science and Higher Education of the Russian Federation (agreement no.~\mbox{075-15-2025-303}).
The work of Anastasia Vikulova was supported by the project SERI REF-1131-552105.

\medskip
\textbf{AI disclosure.}
The ideas of Examples~\ref{example:dP4} and~\ref{example:dP6} as well as of the proof of the auxiliary assertions in Sections~\ref{section:dP4-Pic} and~\ref{section:dP6-Pic} needed for these examples were suggested by
OpenAI ChatGPT-5.6 Sol.  The authors independently checked every argument, wrote the final text, and take full responsibility for its content.

\section{Preliminaries}
\label{section:preliminaries}

In this section we collect auxiliary facts
concerning points on surfaces. The first of them is the
theorem of Lang and Nishimura.

\begin{theorem}[{see e.g.~\cite[Lemma~1.1]{VA}}]
\label{theorem:Lang-Nishimura}
Let $X$ and $Y$ be smooth projective varieties over a field $\KK$.
Suppose that $X$ is birational to~$Y$. Then $X$ has a $\KK$-point if and only if~$Y$ has a $\KK$-point.
\end{theorem}

The following result is well-known.

\begin{theorem}
\label{theorem:dP-with-points}
Let $S$ be a del Pezzo
surface of degree $d$ over a field~$\KK$.
Suppose that either $d\in\{1,5,7\}$, or $d=8$ and $S_{\bar{\KK}}\not\cong\PP^1\times\PP^1$.
Then $S$ has a $\KK$-point.
\end{theorem}
\begin{proof}
If $d=1$, then the unique base point of the anticanonical linear system $|-K_S|$ is defined over $\KK$.
If $d=5$, then $S$ has a $\KK$-point by
a result going back to Enriques, see for instance \cite[Theorem~2.5]{VA}.
If either $d=7$, or $d=8$ and $S_{\bar{\KK}}\not\cong\PP^1\times\PP^1$, then
$S$ contains a $(-1)$-curve which is defined over $\KK$.
A $(-1)$-curve is a line in the anticanonical embedding of $S$,
so that this line (and hence the surface $S$) contains a $\KK$-point.
\end{proof}

The next theorem describes birational models of a geometrically rational surface on which finite groups of birational selfmaps regularize.

\begin{theorem}\label{theorem:regularization}
Let $S$ be a geometrically rational surface over a field of characteristic zero, and let $G\subset\Bir(S)$ be a finite subgroup.
Then there exists a smooth projective surface $T$ birational to $S$ with~\mbox{$G\subset\Aut(T)$}, such that
either $T$ is a del Pezzo surface and~\mbox{$\rkPic(T)^G=1$,} or there is a $G$-equivariant conic bundle $\phi\colon T\to C$
and~\mbox{$\rkPic(T)^G=2$.}
\end{theorem}

\begin{proof}
Regularize the action of~$G$
and run a $G$-Minimal Model Program.
We refer the reader to~\mbox{\cite[Theorems~3.6 and~3.8]{DI}}
for details.
\end{proof}

We will need the following observation concerning finite groups which act by automorphisms
of del Pezzo surfaces.

\begin{lemma}\label{lemma:dP-regularization}
Let $\KK$ be a field of characteristic zero, and let $T$ be a del Pezzo surface of degree $2$ or $1$ over $\KK$
such that $\rkPic(T)=2$.
Suppose that there exists a birational morphism~\mbox{$\pi\colon T\to S$}, where $S$ is a del Pezzo surface over $\KK$
such that $\rkPic(S)=1$. Let $G$ be a subgroup of $\Aut(T)$. Then $G$ is isomorphic to $\mumu_n\times G'$, where
$n\le 2$, and~\mbox{$G'\subset\Aut(S)$} such that there exists an action of $G'$ on $T$ and a $G'$-equivariant birational morphism~\mbox{$T\to S$}.
\end{lemma}

\begin{proof}
If $T$ is a del Pezzo surface of degree $2$ (respectively,  $1$), then the linear system~$|-K_T|$ (respectively,  $|-2K_T|$) defines a double cover $T \to \mathbb{P}^2$
(respectively, a double cover~\mbox{$T \to \mathbb{P}(1:1:2)$}). Denote by $\sigma$ the Galois involution of this double cover. Note that $\sigma$ commutes with any finite group $G \subset \Aut(T)$, because the linear system~$|-K_T|$ (respectively,  $|-2K_T|$) is $G$-invariant.

Let $E$ be the exceptional divisor of~\mbox{$\pi\colon T\to S$}, and let $\Sigma\cong\mumu_2$ be the subgroup of~\mbox{$\Aut(T)$}
generated by $\sigma$. Observe that $E$ is not $\sigma$-invariant since
$$
\rkPic(T)^{\Sigma} = \rkPic(T / \Sigma) = 1,
$$
and therefore $\Pic(T)^{\Sigma} = \ZZ K_T$.
Thus there exists a birational morphism
$$
\pi\sigma\colon T \to S
$$
with exceptional divisor $\sigma(E)$. Moreover, one has $\rkPic(T)=2$, and therefore there are exactly two extremal rays generated by classes of $E$ and $\sigma(E)$ in $\Pic(T)$.

Any automorphism of $T$ either preserves $E$ and $\sigma(E)$, or swaps $E$ and $\sigma(E)$. Let~$G_0$ be the subgroup of $G \subset \Aut(T)$ which consists of elements preserving $E$.
Then either~\mbox{$G_0 = G$}, or~$G_0$ is a subgroup of index $2$ in $G$. In the former case the morphism~\mbox{$\pi\colon T\to S$} is $G$-equivariant, and $G$ is isomorphic to a subgroup $G'$ of $\Aut(S)$.

In the latter case denote by $\widetilde{G} \subset \Aut(T)$ the group consisting of all elements $g_0 \in G_0$ and all elements $\sigma g$ for $g \in G \setminus G_0$.
Then $E$ is $\widetilde{G}$-invariant, because $g_0(E) = E$ and
$$
\sigma g (E) = \sigma (\sigma(E)) = E.
$$
Therefore, the morphism~\mbox{$\pi\colon T\to S$} is $\widetilde{G}$-equivariant, and $\widetilde{G}$ is isomorphic to a subgroup~$G'$ of $\Aut(S)$. Moreover, if $\sigma \notin G$, then $G$ is isomorphic to $\widetilde{G}$, and if $\sigma \in G$, then $\widetilde{G}$ coincides with $G_0$, and so $G$ is isomorphic to $\Sigma \times \widetilde{G}$.
Thus $G$ is either isomorphic to $G'$, or isomorphic to $\mumu_2\times G'$ for some subgroup $G'\subset\Aut(S)$.
\end{proof}

\begin{remark}
Actually Lemma~\ref{lemma:dP-regularization} holds for arbitrary fields and geometrically integral regular del Pezzo surfaces. The proof is the same, and the properties of the corresponding involutions over arbitrary fields are described in \cite[Proposition 4.18]{BFSZ}.
\end{remark}

\section{Picard groups of del Pezzo surfaces of degree $4$}
\label{section:dP4-Pic}

In this section we compute Picard ranks of certain del Pezzo surfaces of degree~$4$.
First of all, let us introduce the notation related to del Pezzo surfaces of degree~$4$ and
recall the description of their geometry. More details on smooth del Pezzo surfaces of degree~$4$ can be found in~\cite{KST} and~\cite{VAV}.

Let $S \subset \PP^4$ be a  del Pezzo surface of degree~$4$ over a perfect field $\KK$ of characteristic different from~$2.$ Let $Q$ and $\widetilde{Q}$ be two quadrics in~$\PP^4$ such that $S=Q \cap \widetilde{Q}.$  Let
$\mathcal{L}$ be the pencil of quadrics generated by $Q$ and $\widetilde{Q}.$ Let~$\mathscr{S} \subset \mathcal{L} \cong \PP^1$ be the subscheme of degree~$5$ parametrizing the degenerate quadrics in the pencil~$\mathcal{L}$.  Write
$$
\mathscr{S}_{\bar{\KK}}=\{\alpha_1,\alpha_2,\alpha_3,\alpha_4,\alpha_5\},
$$
and for any~\mbox{$i\in \{1,2,3,4,5\}$}  denote by $Q_i$ the singular quadric in $\mathcal{L}_{\bar{\KK}}$ associated with~$\alpha_i.$ It is well known that any~\mbox{$Q_i \subset \PP^4_{\bar{\KK}}$} is a cone over a smooth quadric in~$\PP^3_{\bar{\KK}}$. So we get two rulings on $Q_i$ which come form two rulings on the quadric in~$\PP^3_{\bar{\KK}}$. These rulings on~$Q_i$ in the intersection with~$S_{\bar{\KK}}$ give us two conic bundle structures on $S_{\bar{\KK}}$. For any~\mbox{$i\in \{1,2,3,4,5\}$} denote by~$C_i$ and~$C'_i$ the classes of fibers of conic bundles coming from  two rulings on $Q_i.$ By~\mbox{\cite[Proposition~3.1]{KST}} we have
\begin{gather*}
-K_S \sim C_i+C'_i \;\;\; \text{for} \;\;  i\in \{1,2,3,4,5\};  \\
C^2_i=C'^2_i=0 \;\;\; \text{for} \;\;  i\in \{1,2,3,4,5\};  \\
C_i \cdot C'_i=2  \;\;\; \text{for} \;\;  i\in \{1,2,3,4,5\};  \\
C_i \cdot C_j=C'_i \cdot C'_j=C_i \cdot C'_j=1  \;\;\; \text{for pairwise distinct} \;\;  i,j\in \{1,2,3,4,5\}.
\end{gather*}

\begin{lemma}[{cf. \cite[Proposition~2.2]{VAV}}]\label{lemma:dP4Picardspace}
Let $S$ be a del Pezzo surface of degree~$4$ over an algebraically closed field~$\KK$ of characteristic different from~$2.$
For~\mbox{$i\in \{1,2,3,4,5\}$}, denote~\mbox{$l_i=C_i-C'_i.$}
Then
\begin{equation}\label{eq:Pic-Q-1}
\Pic(S) \otimes \mathbb{Q} = \mathbb{Q}K_S \oplus \bigoplus_{i=1}^5  \mathbb{Q}l_i.
\end{equation}
\end{lemma}

\begin{proof}
Put
$$
h=\frac{1}{2}\left(-K_S+C_1+C_2+C_3+C_4+C_5 \right).
$$
By~\cite[Proposition~2.2]{VAV} we get
\begin{equation}\label{eq:Pic-Q-2}
\Pic(S) \otimes \QQ = \QQ h \oplus \bigoplus_{i=1}^5  \QQ C_i.
\end{equation}
For any~\mbox{$i\in \{1,2,3,4,5\}$} we have $C_i=\frac{1}{2}\left(l_i-K_S \right).$
So~\eqref{eq:Pic-Q-1} is obtained from~\eqref{eq:Pic-Q-2} by a change of basis in the $\QQ$-vector space.
\end{proof}

Let $\KK(\alpha_i)$ be a minimal field extension of~$\KK$ over which $\alpha_i$ is defined for~\mbox{$i\in \{1,2,3,4,5\}$}. Note that for~\mbox{$i\in \{1,2,3,4,5\}$} the quadric cone~$Q_i$ is defined over~$\KK(\alpha_i).$  Let~\mbox{$H \subset \PP^4_{\KK(\alpha_i)}$} be a hyperplane which does not contain a singular point of~$Q_{i}.$   Put $q_{i}=Q_{i} \cap H.$ Denote by
$$
\varepsilon_{i}\in \KK(\alpha_i)^*/(\KK(\alpha_i)^*)^2
$$
the discriminant of the quadric $q_{i}$  up to multiplication by a square in~$\KK(\alpha_i)^*.$ It is not hard to see that~$\varepsilon_{i}$ does not depend on the choice of~$H.$ Note that the natural action of the Galois group~$\Gal(\bar{\KK}/\KK)$ on the set~$\{\alpha_1,\alpha_2,\alpha_3,\alpha_4,\alpha_5\}$ induces the action on the set~$\{1,2,3,4,5\},$ that is for any~$g \in \Gal(\bar{\KK}/\KK)$ and~\mbox{$i\in \{1,2,3,4,5\}$} we have
$$
g(\alpha_i)=\alpha_{g(i)} \; \text{and} \; g(Q_i)=Q_{g(i)}
$$
 and, in particular,~$g(\varepsilon_{i})=\varepsilon_{g(i)},$ since the discriminant does not depend on the choice of hyperplane section.

We now describe a procedure for computing the Picard rank of a del Pezzo surface of degree $4$.

\begin{lemma}\label{lemma:rkPicfordP4}
Let $S$ be a del Pezzo surface of degree~$4$ over a perfect field $\KK$ of characteristic different from~$2$. Let~$\mathscr{T}$ be the set of representatives of $\Gal(\bar{\KK}/\KK)$-orbits on~$\{1,2,3,4,5\}$.  Then
\begin{equation*}
\rkPic(S)=1+\#\{ \tau \in \mathscr{T} \mid \varepsilon_{\tau}=1\}.
\end{equation*}
\end{lemma}

\begin{proof}
By Lemma~\ref{lemma:dP4Picardspace} we have
$$
\Pic(S_{\bar{\KK}}) \otimes \mathbb{Q}= \mathbb{Q}K_S \oplus \bigoplus_{i=1}^{5}  \mathbb{Q}l_{i},
$$
where~\mbox{$l_{i}=C_{i}-C'_{i}$}. For any~\mbox{$g \in \mathrm{Gal}(\bar{\KK}/\KK)$} and any~\mbox{$i\in \{1,2,3,4,5\}$}  we have that $g$ maps the quadratic cone $Q_i$ to the quadratic cone $Q_{g(i)},$ so 
$$
\{g(C_{i}), g(C'_{i})\}=\{C_{g(i)}, C'_{g(i)}\}.
$$
In particular, we have~$g(l_{i})=\pm l_{g(i)}.$

Therefore $\Pic(S_{\bar{\KK}}) \otimes \mathbb{Q}$ can be decomposed into a direct sum of $\Gal(\bar{\KK}/\KK)$-invariant subspace $\mathbb{Q}K_S$ and $|\mathscr{T}|$ subspaces $\bigoplus_{i \in \Xi} \mathbb{Q}l_{i}$, where $\Xi$ is a $\Gal(\bar{\KK}/\KK)$-orbit on~$\{1,2,3,4,5\}$.

Note that $(\mathbb{Q}K_S)^{\Gal(\bar{\KK}/\KK)} = \mathbb{Q}K_S$.

Consider $\tau \in \mathscr{T}$ and a quadric surface $q_{\tau}$ corresponding to~$\tau$. Put 
$$
G_{\tau}=\Gal(\bar{\KK}/\KK(\alpha_{\tau})).
$$
  By~\cite[Lemma~3.5]{KST}, we know that~\mbox{$\rkPic(q_{\tau})=2$} if and only if~\mbox{$\varepsilon_{\tau}=1.$} First of all,  consider~$\tau$ such that~\mbox{$\varepsilon_{\tau}=1$}.  Since $\rkPic(q_{\tau})=2,$ the group~$G_{\tau}$ preserves both rulings of~$(q_{\tau})_{\bar{\KK}}$ and, thus, fixes $C_{\tau}$ and~$C'_{\tau}.$  Therefore, the ordered pair $(g(C_{\tau}), g(C'_{\tau}))$ depends only on~$g(\tau).$ So after possibly interchanging the two classes in some of the pairs, we may assume that
$$
C_{g(\tau)}=g(C_{\tau}) \quad \text{and} \quad C'_{g(\tau)}=g(C'_{\tau})
$$
 for any~\mbox{$g \in \mathrm{Gal}(\bar{\KK}/\KK)$}. In particular, we have $g(l_{\tau})=l_{g(\tau)}$ for any~$g \in \mathrm{Gal}(\bar{\KK}/\KK)$. Therefore if $\Xi$ is a $\Gal(\bar{\KK}/\KK)$-orbit on~$\{1,2,3,4,5\}$ containing $\tau$ then
$$
\left(\bigoplus_{i \in \Xi} \mathbb{Q}l_{i}\right)^{\Gal(\bar{\KK}/\KK)} = \mathbb{Q} \left( \sum_{i \in \Xi} l_i \right)
$$
is a one-dimensional subspace.

If~$\varepsilon_{\tau}\neq 1$, then there is $g \in G_{\tau}$ such that $g(l_{\tau})=-l_{\tau}$. Therefore if $\Xi$ is a $\Gal(\bar{\KK}/\KK)$-orbit on~$\{1,2,3,4,5\}$ containing $\tau$ then
$$
\left(\bigoplus_{i \in \Xi} \mathbb{Q}l_{i}\right)^{\Gal(\bar{\KK}/\KK)} = 0.
$$

This gives us that
$$
\rkPic(S) = \dim\left(\left(\Pic(S_{\bar{\KK}}) \otimes \mathbb{Q}\right)^{\Gal(\bar{\KK}/\KK)}\right)   = 1+\#\{ \tau \in \mathscr{T} \mid \varepsilon_{\tau}=1\}.
$$
\end{proof}

Let us see this lemma in action.

\begin{example}\label{example:dP4rkPicinaction}
Consider a del Pezzo surface $S$ of degree~$4$ over the field $\QQ$
defined in~$\PP^4$ with homogeneous coordinates $x$, $y$, $z$, $t$, and $w$ by equations
$f=\tilde{f}=0$, where
$$
f=x^2+y^2+z^2+t^2+w^2,\quad
\tilde{f}=x^2-y^2+z^2+2zt-t^2.
$$
Let us prove that~\mbox{$\rkPic(S)=1$.} Denote by~$\mathcal{L}$  the pencil of quadrics generated by quadrics~\mbox{$f=0$} and $\tilde{f}=0$ in~$\PP^4.$   The discriminant of a quadric defined by the equation~\mbox{$\tilde{f}-\cals f=0$} in~$\mathcal{L}$ is
$$
\mathrm{disc}(\tilde{f}-\cals f)=-\cals(\cals-1)(\cals+1)(\cals^2-2),
$$
so that the subscheme parametrizing the degenerate quadrics is  
$$
\mathscr{S}(\bar{\QQ})=\{0, 1, -1, \sqrt{2}, -\sqrt{2}\}.
$$
 We have $\mathscr{T}=\{1,2,3,4\}.$

Let~$\tau=1,$ that is  $\alpha_1=0.$ The quadric surface $q_1=Q_1 \cap \{w=0\}$ can be defined by the equation
$$
x^2-y^2+z^2+2zt-t^2=0
$$
in $\PP^3$ with homogeneous coordinates $x$, $y$, $z$, and $t.$
So $\varepsilon_1=2 \notin (\QQ^*)^2.$

Let~$\tau=2,$ that is  $\alpha_2=1.$ The quadric surface $q_2=Q_2 \cap \{x=0\}$ can be defined by the equation
$$
2y^2+2t^2-2zt+w^2=0
$$
in $\PP^3$ with homogeneous coordinates $y$, $z$, $t$, and $w$.
So $\varepsilon_2=-2 \notin (\QQ^*)^2.$

Let~$\tau=3,$ that is  $\alpha_3=-1.$ The quadric surface $q_{3}=Q_{3} \cap \{y=0\}$ can be defined by the equation
$$
2x^2+2z^2+2zt+w^2=0
$$
in $\PP^3$ with homogeneous coordinates $x$, $z$, $t$, and $w$.
So $\varepsilon_{3}=-2 \notin (\QQ^*)^2.$

Let~$\tau=4,$ that is  $\alpha_4=\sqrt{2}.$ The quadric surface $q_{4}=Q_{4}\cap \{z=0\}$ can be defined by the equation
$$
(1-\sqrt{2})x^2-(1+\sqrt{2})y^2-(1+\sqrt{2})t^2-\sqrt{2}w^2=0
$$
in $\PP^3$ with homogeneous coordinates $x$, $y$, $t$, and $w$.
So $\varepsilon_{4}=2+\sqrt{2} \notin (\QQ(\sqrt{2})^*)^2,$ since
$$
(2-\sqrt{2})(2+\sqrt{2})=2 \notin (\QQ^*)^2.
$$
Therefore, by Lemma~\ref{lemma:rkPicfordP4} we get~$\rkPic(S)=1.$

\end{example}

\section{Birational automorphisms of del Pezzo surfaces of degree $4$}
\label{section:dP4}

In this section we estimate Jordan constants
of birational automorphism groups of del Pezzo surfaces of degree $4$
without points.
Let us start with an example which shows that the bound from Theorem~\ref{theorem:previous}(ii)
is attained on a del Pezzo surface of degree~$4$ with Picard rank~$1$.

\begin{example}[{cf. \cite[Example~3.10]{ShramovVikulova}}]
\label{example:dP4}
Let $S$ be a surface over the field $\QQ$
defined in~$\PP^4$ with homogeneous coordinates $x$, $y$, $z$, $t$, and $w$ by equations
$$
\left\{
\begin{aligned}
&x^2+y^2+z^2+t^2+w^2=0,\\
&x^2-y^2+z^2+2zt-t^2=0.
\end{aligned}
\right.
$$
Then $S$ is a del Pezzo surface of degree $4$ without $\QQ$-points. By Example~\ref{example:dP4rkPicinaction} we get~\mbox{$\rkPic(S)=1$.}

The automorphism group of~$S$ contains a subgroup
$$
G\cong\mumu_2^2\rtimes\mumu_4,
$$
such that generators $\sigma_1$ and $\sigma_2$ of $\mumu_2^2$ act on~$\PP^4$ as
\begin{gather*}
\sigma_1\colon [x:y:z:t:w]\mapsto [-x:y:z:t:w],\\
 \sigma_2\colon [x:y:z:t:w]\mapsto [x:-y:z:t:w],
\end{gather*}
and a generator $\tau$ of $\mumu_4$ acts on~$\PP^4$ as
$$
\tau\colon [x:y:z:t:w]\mapsto [y:x:-t:z:w].
$$
It is straightforward to see that $\tau\sigma_1\tau^{-1}=\sigma_2.$
So $G$ is not abelian. This means that
$$
J(\Aut(S))\ge J(G) > 1.
$$
On the other hand, by Theorem~\ref{theorem:previous}(ii) we have $J(\Aut(S)) \le 2$. Therefore, $S$ is a minimal del Pezzo surface of degree~$4$ without $\QQ$-points such that~\mbox{$J(\Aut(S)) = 2$}.
\end{example}

The next theorem describes birational models of a del Pezzo surface of degree~$4$
which has Picard rank~$1$ and does not have points. Recall that such a surface has no points of odd degree  (see, for example,~\cite[Proposition~3.2]{HKT}).

\begin{theorem}[{see \cite[Theorems~1.6(ii) and 4.4]{Iskovskikh96}}]
\label{theorem:dP4-models}
Let $\KK$ be a field of characteristic zero, and let $S$ be a del Pezzo surface of degree $4$ over $\KK$
such that $S(\KK)=\varnothing$ and~\mbox{$\rkPic(S)=1$.}
Let $S'$ be a surface birational to~$S$.
Assume that $S'$ is either a del Pezzo surface with~\mbox{$\rkPic(S')=1$,} or a surface with a conic bundle structure and $\rkPic(S')=2$.
Then~$S'\cong S$.
\end{theorem}

\begin{corollary}
\label{corollary:dP4-models}
Let $\KK$ be a field of characteristic zero, and let $S$ be a del Pezzo surface of degree $4$ over $\KK$
such that $S(\KK)=\varnothing$ and $\rkPic(S)=1$.
Let $T$ be a surface birational to~$S$.
Assume that $T$ is either a del Pezzo surface, or a surface with a conic bundle structure.
Then either $T\cong S$, or $T$ is a del Pezzo surface of degree $2$ such that $\rkPic(T)=2$ and there exists
a birational morphism~\mbox{$T\to S$}.
\end{corollary}

\begin{proof}
Consider a minimal model $S'$ of $T$. Thus, $S'$ is either a del Pezzo surface with~\mbox{$\rkPic(S')=1$}, or a surface with a conic bundle structure and $\rkPic(S')=2$.
Furthermore, there exists a birational morphism $\pi\colon T\to S'$.
Moreover, if $T$ has a conic bundle structure, then we can choose $S'$ which has it as well.
On the other hand, we know from Theorem~\ref{theorem:dP4-models} that $S'\cong S$ (and in particular $S'$ has no conic bundle structure).
We conclude that $T$ is a del Pezzo surface obtained by several blow ups from $S$.

Note that $\pi$ cannot be a blow up of a $\KK$-point or of two $\KK$-points, because
$S$ has no $\KK$-points at all. We also know that the degree of $T$ cannot be equal to $1$, because otherwise~$T$
has a $\KK$-point by Theorem~\ref{theorem:dP-with-points}, and hence
$S$ has a $\KK$-point by Theorem~\ref{theorem:Lang-Nishimura}.
This implies that either $T\cong S$, or $T$ is a del Pezzo surface of degree $2$ such that $\rkPic(T)=2$.
\end{proof}

Now we prove the main result of this section.

\begin{proposition}
\label{proposition:dP4}
Let $\KK$ be a field of characteristic zero, and let $S$ be a del Pezzo surface of degree $4$ over $\KK$
such that $\rkPic(S)=1$.
Suppose that $S(\KK)=\varnothing$. Then $J(\Bir(S))\le 2$.
\end{proposition}

\begin{proof}
Let $G\subset\Bir(S)$ be a finite subgroup. According to Theorem~\ref{theorem:regularization},
there is a surface~$T$ birational to $S$ such that~\mbox{$G\subset \Aut(T)$}, and $T$ is either a del Pezzo surface, or a surface with a conic bundle structure.
Corollary~\ref{corollary:dP4-models} implies that either $T\cong S$, or $T$ is a del Pezzo surface of degree $2$ such that~\mbox{$\rkPic(T)=2$} and there exists
a birational morphism~\mbox{$T\to S$}.
In the former case one has $J(G)\le 2$ by Theorem~\ref{theorem:previous}(ii).
In the latter case one has~\mbox{$J(G)\le J(\Aut(S))$} by Lemma~\ref{lemma:dP-regularization}.
Now Theorem~\ref{theorem:previous}(ii) shows that~\mbox{$J(G)\le 2$} in this case as well.
\end{proof}

\section{Construction of a del Pezzo surface of degree $6$}
\label{section:dP6-Pic}

In this section we construct a del Pezzo surface of degree~$6$ with certain special properties which we need in the next section.
Before doing this, let us prove some auxiliary arithmetic facts.

Set $\LL=\QQ(\xi_7+\xi_7^{-1})$,
where $\xi_7$ is a nontrivial seventh root of unity. Let~$|\cdot|_2$ be the $2$-adic absolute value
on the field $\QQ$, so that the completion of $\QQ$ with respect to this absolute value is the field of $2$-adic numbers $\QQ_2$.
By~\cite[Chapter 2, \S10]{Frohlich} there is an absolute value $\widetilde{|\cdot|}_2$  on~$\LL$ extending the absolute value~$|\cdot|_2$ on~$\QQ$.
Let $\LL_2$ be the completion of $\LL$ with respect to~$\widetilde{|\cdot|}_2$.

\begin{lemma}\label{lemma:completeQ2}
The extension $\QQ_2 \subset \LL_2$ is  unramified.
\end{lemma}

\begin{proof}
 A defining polynomial of $\LL$ is
$$
\chi(\theta)=\theta^3+\theta^2-2\theta-1.
$$
Over the field of two elements~$\mathbb{F}_2$ this polynomial is equal to
$$
\chi_2(\theta)=\theta^3+\theta^2+1
$$
which is irreducible. So we get that $\LL_2=\LL \otimes_{\QQ}\QQ_2$ is an unramified extension of~$\QQ_2.$
\end{proof}

\begin{lemma}\label{lemma:nosolutionoverL3}
 Denote by $\sigma$ the generator of the Galois group $\mathrm{Gal}(\LL_2/\QQ_2)$ such that
$$
\sigma(\xi_7+\xi_7^{-1})=\xi_7^2+\xi_7^{-2}.
$$
Then equation
\begin{equation}\label{equation:xhelvetikaincompletion}
\calx\sigma(\calx)\sigma^2(\calx)+(\calx\sigma(\calx)+\calx\sigma^2(\calx)+\sigma(\calx)\sigma^2(\calx))-7(\calx+\sigma(\calx)+\sigma^2(\calx))-7=0
\end{equation}
has no solutions in~$\LL_2.$
\end{lemma}

\begin{proof}
Let $v_2$ be the valuation
associated with the $2$-adic absolute value $|\cdot|_2$, that is
$$
|a|_2=2^{-v_2(a)}
$$
for any~$a \in \QQ_2.$
By~\mbox{\cite[Chapter 1, \S 4, Corollary~1]{Frohlich}} the valuation $v_2$ extends to a valuation~$\widetilde{v}_2$ on~$\LL_2$.
Since~\mbox{$\QQ_2 \subset \LL_2$} is an unramified extension by Lemma~\ref{lemma:completeQ2}, we see from~\mbox{\cite[Chapter~1, \S5]{Frohlich}} that $\widetilde{v}_2(a) \in \ZZ$ for any $a \in \LL^{\text{*}}_2$.

Put $\caly=\calx+1.$ Then the equation~\eqref{equation:xhelvetikaincompletion} can be written as
$$
\mathcal{N}_{\LL_2/\QQ_2}(\caly)-8\mathrm{Tr}_{\LL_2/\QQ_2}(\caly)+16=0,
$$
where
$$
\mathcal{N}_{\LL_2/\QQ_2}(\caly)=\caly\sigma(\caly)\sigma^2(\caly) \;\; \text{and} \;\; \mathrm{Tr}_{\LL_2/\QQ_2}(\caly)=\caly+\sigma(\caly)+\sigma^2(\caly).
$$
By~\cite[Chapter 2, \S10]{Frohlich} we get that $\widetilde{v}_2(\caly)=\widetilde{v}_2(\sigma(\caly))=\widetilde{v}_2(\sigma^2(\caly)).$
So we have
$$
\widetilde{v}_2\left(\mathcal{N}_{\LL_2/\QQ_2}(\caly)\right)=3\widetilde{v}_2(\caly) \;\; \text{and} \;\; \widetilde{v}_2\left( 8\mathrm{Tr}_{\LL_2/\QQ_2}(\caly)\right) \ge 3+\widetilde{v}_2(\caly).
$$
Thus, if $\widetilde{v}_2(\caly) \ge 2,$ then
$$
\widetilde{v}_2 \left( \mathcal{N}_{\LL_2/\QQ_2}(\caly)-8\mathrm{Tr}_{\LL_2/\QQ_2}(\caly)+16 \right) = 4,
$$
if $\widetilde{v}_2(\caly) \le 1,$ then
$$
\widetilde{v}_2 \left( \mathcal{N}_{\LL_2/\QQ_2}(\caly)-8\mathrm{Tr}_{\LL_2/\QQ_2}(\caly)+16 \right) = 3\widetilde{v}_2(\caly).
$$
In any case we get that
$$
\widetilde{v}_2 \left( \mathcal{N}_{\LL_2/\QQ_2}(\caly)-8\mathrm{Tr}_{\LL_2/\QQ_2}(\caly)+16 \right) \neq \widetilde{v}_2(0) = +\infty.
$$
Therefore, \eqref{equation:xhelvetikaincompletion} has no solutions in~$\LL_2.$
\end{proof}

\begin{corollary}\label{corollary:nosolutionoverL3}
Equation~\eqref{equation:xhelvetikaincompletion} has no solutions in~$\LL.$
\end{corollary}

\begin{proof}
We know from Lemma~\ref{lemma:nosolutionoverL3} that~\eqref{equation:xhelvetikaincompletion} has no solutions in the completion~$\LL_2$ of~$\LL$.
This means that~\eqref{equation:xhelvetikaincompletion} has no solutions in~$\LL$ either.
\end{proof}

Now we are ready to  consider an example of del Pezzo surface of degree~$6$ which we need in the next section.

\begin{lemma}\label{lemma:conditionsonminimaldP6}
Let~\mbox{$\mathcal{R}=\mathrm{R}_{\LL/\QQ}(\PP^1)$} be the Weil restriction of scalars of~$\PP^1$. Let $\widetilde{S}$ be a surface in
$$
\mathcal{R}_{\LL} \cong \PP^1_{[x_0:x_1]} \times \PP^1_{[y_0:y_1]} \times \PP^1_{[z_0:z_1]}
$$
defined by equation
\begin{equation}\label{eq:dP6inWeilrestriction5}
x_1y_1z_1+x_0y_1z_1+x_1y_0z_1+x_1y_1z_0-7(x_0y_0z_0+x_1y_0z_0+x_0y_1z_0+x_0y_0z_1)=0.
\end{equation}
The following assertions hold:
\begin{enumerate}
\renewcommand\labelenumi{\rm (\roman{enumi})}
\renewcommand\theenumi{\rm (\roman{enumi})}

\item\label{conditiondescent}
there is a unique surface $S \subset \mathcal{R}$ such that $S_{\LL} = \widetilde{S}$;

\item\label{conditiondp6}
$S$ is a smooth del Pezzo surface of degree $6$;

\item\label{conditionPic1}
one has
$\rkPic(S)=1;$

\item\label{conditionwitoutpoints}
one has
$S(\QQ)=\varnothing$;

\item\label{conditionfinitesubgroup}
there is a subgroup $\mumu_7 \rtimes \mumu_3$ in $\Aut(S),$ such that $ \mumu_3$ acts nontrivially  on $\mumu_7.$
\end{enumerate}
\end{lemma}

\begin{proof}
Denote by $\sigma$ the generator of the Galois group $\mathrm{Gal}(\LL/\QQ)\cong\mumu_3$ such that
$$
\sigma(\xi_7+\xi_7^{-1})=\xi_7^2+\xi_7^{-2}.
$$

Let us prove assertion~\ref{conditiondescent}.  Recall that $\mathrm{Gal}(\LL/\QQ)$ acts on $\mathcal{R}_{\LL}$ by cyclic permutation of copies of~$\PP^1$ with the natural action on the scalars. Observe that equation~\eqref{eq:dP6inWeilrestriction5} is invariant under the action of~$\mathrm{Gal}(\LL/\QQ).$ So by~\cite[A.65]{Milne} there exists a unique projective surface~\mbox{$S \subset \mathcal{R}$} such that $S_{\LL} = \widetilde{S}.$

Let us prove~\ref{conditiondp6}. The smoothness of the surface $S$ is equivalent to the smoothness of $\widetilde{S}$ which can be proved by direct computation of partial derivatives.
Since~$\widetilde{S}$ is a hypersurface of tridegree $(1,1,1)$ in~\mbox{$\PP^1_{\LL} \times \sigma_*\,\PP^1_{\LL} \times \sigma^2_*\,\PP^1_{\LL}$}, we see from adjunction formula that it
is a del Pezzo surface of degree~$6.$ Therefore, $S$ is also a del Pezzo surface of degree~$6.$

Let us prove~\ref{conditionPic1}. Consider the diagram
$$
\begin{tikzcd}[row sep=25pt, column sep=1pt]
& \sigma_*\,\PP^1_{\LL} \times \sigma^2_*\,\PP^1_{\LL}&\\
&S_{\LL} \arrow[u, "\nu_1"]\arrow[ld, "\nu_2"']\arrow[rd,  "\nu_3"] & \\
\sigma^2_*\,\PP^1_{\LL} \times \PP^1_{\LL} && \PP^1_{\LL} \times \sigma_*\,\PP^1_{\LL}
\end{tikzcd}
$$
where
$$
\PP^1_{\LL}=\PP^1_{[x_0:x_1]}, \;\; \sigma_*\,\PP^1_{\LL}=\PP^1_{[y_0:y_1]} \;\; \text{and} \;\; \sigma^2_*\,\PP^1_{\LL}=\PP^1_{[z_0:z_1]}.
$$
For  $i \in \{1,2,3\}$ the morphism
$(\nu_i)_{\bar{\QQ}}$ is the blowup at the points
$$
([1:\sqrt{-7}],[1:-\sqrt{-7}]) \;\; \text{and} \;\; ([1:-\sqrt{-7}],[1:\sqrt{-7}]).
$$
Denote by $E_i$ and $F_i$ the exceptional curves on~$S_{\bar{\QQ}}$ contracted by  $(\nu_i)_{\bar{\QQ}}$ for~\mbox{$i \in \{1,2,3\},$} so that
$$
(\nu_i)_{\bar{\QQ}}(E_i)=([1:\sqrt{-7}],[1:-\sqrt{-7}]) \;\; \text{and} \;\; (\nu_i)_{\bar{\QQ}}(F_i)=([1:-\sqrt{-7}],[1:\sqrt{-7}]).
$$
Note that the Galois group~$\mathrm{Gal}(\LL/\QQ)$ permutes the contractions $\nu_1,$~$\nu_2$, and~$\nu_3$. This means that~$\mathrm{Gal}(\LL/\QQ)$ acts transitively on the set of pairs  $\{E_1, F_1\}$, $\{E_2, F_2\}$, and $\{E_3, F_3\}$.
Let $\MM=\QQ(\sqrt{-7})$,  and let~\mbox{$\mathbb{F}=\MM\LL=\QQ(\xi_7)$}.
Since $\sqrt{-7} \notin \LL,$ we get a non-trivial action of the Galois group $\mathrm{Gal}(\mathbb{F}/\LL)\cong\mumu_2$ on the set of $(-1)$-curves with the orbits~$\{E_1, F_1\},$ $\{E_2, F_2\}$ and $\{E_3, F_3\}.$
Thus, $\mathrm{Gal}(\mathbb{F}/\QQ)$ acts transitively on the set of $(-1)$-curves $\{E_1, E_2, E_3, F_1, F_2, F_3\}$.
This means that
$$
\Pic(S)=\Pic(S_{\mathbb{F}})^{\mathrm{Gal}(\mathbb{F}/\QQ)}=\ZZ \cdot (E_1+E_2+E_3+F_1+F_2+F_3),
$$
that is $\rkPic(S)=1.$

Let us prove~\ref{conditionwitoutpoints}. The $\QQ$-points on $\mathcal{R}$ are the $\mathrm{Gal}(\LL/\QQ)$-invariant $\LL$-points on $\mathcal{R}_{\LL}$.
This means that any $\QQ$-point on $\mathcal{R}$ can be written as
\begin{equation}\label{equation:pointsonweilrestriction}
([x_0:x_1], [\sigma(x_0):\sigma(x_1)], [\sigma^2(x_0):\sigma^2(x_1)]),
\end{equation}
where $[x_0:x_1] \in \PP^1(\LL).$ So to prove that $S(\QQ)=\varnothing$ it is enough to prove that equation
\begin{equation}\label{eq:dP6inWeilrestrictionwithsigma}
\begin{gathered}
(x_1\sigma(x_1)\sigma^2(x_1)+x_0\sigma(x_1)\sigma^2(x_1)+x_1\sigma(x_0)\sigma^2(x_1)+x_1\sigma(x_1)\sigma^2(x_0))-\\
-7(x_0\sigma(x_0)\sigma^2(x_0)+x_0\sigma(x_0)\sigma^2(x_1)+x_1\sigma(x_0)\sigma^2(x_0)+x_0\sigma(x_1)\sigma^2(x_0))=0
\end{gathered}
\end{equation}
does not have non-zero solutions in~$\LL.$ Note that if $[x_0:x_1]$ is a  solution of~\eqref{eq:dP6inWeilrestrictionwithsigma}, then~\mbox{$x_0 \neq 0$} and $x_1 \neq 0$. So, setting $\calx=\frac{x_1}{x_0}$, we see that to prove that~\eqref{eq:dP6inWeilrestrictionwithsigma} has no non-zero solutions in~$\LL$, it is enough to prove that equation~\eqref{equation:xhelvetikaincompletion} has no  solutions in~$\LL$. The latter follows from Corollary~\ref{corollary:nosolutionoverL3}.

Let us prove~\ref{conditionfinitesubgroup}. It is not hard to see that we can rewrite equation~\eqref{eq:dP6inWeilrestriction5} over~$\mathbb{F}$  as
\begin{equation}\label{eq:rewrite-7}
\begin{gathered}
(1+\sqrt{-7})(x_1+\sqrt{-7}x_0)(y_1+\sqrt{-7}y_0)(z_1+\sqrt{-7}z_0)=\\
=(1-\sqrt{-7})(x_1-\sqrt{-7}x_0)(y_1-\sqrt{-7}y_0)(z_1-\sqrt{-7}z_0).
\end{gathered}
\end{equation}
By the change of coordinates
\begin{equation}\label{eq:newcoordinates}
\begin{gathered}
[\widetilde{x}_0:\widetilde{x}_1]=[x_1-\sqrt{-7}x_0:x_1+\sqrt{-7}x_0];\\
[\widetilde{y}_0:\widetilde{y}_1]=[y_1-\sqrt{-7}y_0:y_1+\sqrt{-7}y_0];\\
[\widetilde{z}_0:\widetilde{z}_1]=[z_1-\sqrt{-7}z_0:z_1+\sqrt{-7}z_0]
\end{gathered}
\end{equation}
equation~\eqref{eq:rewrite-7} transforms into
\begin{equation*}
\widetilde{x}_1\widetilde{y}_1\widetilde{z}_1=\frac{1-\sqrt{-7}}{1+\sqrt{-7}}\widetilde{x}_0\widetilde{y}_0\widetilde{z}_0.
\end{equation*}
Consider the automorphism $\phi \in \Aut(S_{\mathbb{F}})$ defined as
$$
\phi \colon ([\widetilde{x}_0:\widetilde{x}_1],[\widetilde{y}_0:\widetilde{y}_1],[\widetilde{z}_0:\widetilde{z}_1]) \mapsto ([\widetilde{x}_0:\xi_7\,\widetilde{x}_1],[\widetilde{y}_0:\xi_7^2\,\widetilde{y}_1],[\widetilde{z}_0:\xi_7^4\,\widetilde{z}_1]).
$$
It generates a subgroup isomorphic to $\mumu_7$ in $\Aut(S)$. Consider a  generator~$\tau$ of the Galois group~\mbox{$\mathrm{Gal}(\mathbb{F}/\QQ)$} which maps  $\xi_7$ to $\xi_7^5$. Since
$$
\sqrt{-7}=1+2(\xi_7+\xi_7^2+\xi_7^4),
$$
we get that $\tau(\sqrt{-7})=-\sqrt{-7}.$ So the element~$\tau$ acts  on the new coordinates~\eqref{eq:newcoordinates} as
$$
([\widetilde{x}_0:\widetilde{x}_1],[\widetilde{y}_0:\widetilde{y}_1],[\widetilde{z}_0:\widetilde{z}_1]) \mapsto  ([\tau(\widetilde{z}_1):\tau(\widetilde{z}_0)],[\tau(\widetilde{x}_1):\tau(\widetilde{x}_0)],[\tau(\widetilde{y}_1):\tau(\widetilde{y}_0)]).
$$
 One can see that $\phi$ commutes with this action. Indeed,
$$
\tau\phi\left(([\widetilde{x}_0:\widetilde{x}_1],[\widetilde{y}_0:\widetilde{y}_1],[\widetilde{z}_0:\widetilde{z}_1])\right)= ([\xi_7^6\,\tau(\widetilde{z}_1):\tau(\widetilde{z}_0)],[\xi_7^5\,\tau(\widetilde{x}_1):\tau(\widetilde{x}_0)],[\xi_7^3\,\tau(\widetilde{y}_1):\tau(\widetilde{y}_0)])
$$
and
\begin{gather*}
\phi\tau\left(([\widetilde{x}_0:\widetilde{x}_1],[\widetilde{y}_0:\widetilde{y}_1],[\widetilde{z}_0:\widetilde{z}_1])\right)= ([\tau(\widetilde{z}_1):\xi_7\,\tau(\widetilde{z}_0)],[\tau(\widetilde{x}_1):\xi_7^2\,\tau(\widetilde{x}_0)],[\tau(\widetilde{y}_1):\xi_7^4\,\tau(\widetilde{y}_0)])=\\
= ([\xi_7^6\,\tau(\widetilde{z}_1):\tau(\widetilde{z}_0)],[\xi_7^5\,\tau(\widetilde{x}_1):\tau(\widetilde{x}_0)],[\xi_7^3\,\tau(\widetilde{y}_1):\tau(\widetilde{y}_0)]).
\end{gather*}
So $\phi\tau=\tau\phi$  and, therefore, $\phi \in \Aut(S).$ Since $\phi$ does not commute with the cyclic permutation of the coordinates~\eqref{eq:newcoordinates}, we see that it does not commute with the cyclic permutation of the coordinates $[x_0:x_1],$  $[y_0:y_1]$, and $[z_0:z_1]$ either. The latter permutation is an element of order $3$ in $\Aut(S)$ normalizing the subgroup generated by $\phi$.
Therefore, we get a subgroup $\mumu_7 \rtimes \mumu_3$ in $\Aut(S)$ such that~$\mumu_3$ acts nontrivially  on~$\mumu_7$.
\end{proof}

\section{Birational automorphisms of del Pezzo surfaces of degree $6$}
\label{section:dP6}

In this section we estimate Jordan constants
of birational automorphism groups of del Pezzo surfaces of degree $6$
without points. The following result was proved in~\cite{ShramovVikulova}.

\begin{lemma}[{\cite[Lemma~4.1]{ShramovVikulova}}]
\label{lemma:deg-6-bound}
Let $\KK$ be a field of characteristic zero, and let $S$ be a del Pezzo surface of degree $6$ over $\KK$.
Suppose that $S(\KK)=\varnothing$. Then $J(\Aut(S))\le 4$.
Furthermore, if $\rkPic(S)=1$, then $J(\Aut(S))\le 3$.
\end{lemma}

The next example shows that the second bound from Lemma~\ref{lemma:deg-6-bound}
is attained on a del Pezzo surface of degree~$6$ with Picard rank~$1$.

\begin{example}[{cf. \cite[Example~4.2]{ShramovVikulova}}]
\label{example:dP6}
Let $\LL=\QQ(\xi_7+\xi_7^{-1})$, where $\xi_7$ is a nontrivial seventh root of unity.
Consider the Weil restriction of scalars~\mbox{$\mathcal{R}=\mathrm{R}_{\LL/\QQ}(\PP^1)$}.
Let $\widetilde{S}$ be a hypersurface in
$$
\mathcal{R}_{\LL} \cong \PP^1_{[x_0:x_1]} \times \PP^1_{[y_0:y_1]} \times \PP^1_{[z_0:z_1]}
$$
defined by the equation
$$
x_1y_1z_1+x_0y_1z_1+x_1y_0z_1+x_1y_1z_0-7(x_0y_0z_0+x_1y_0z_0+x_0y_1z_0+x_0y_0z_1)=0.
$$
By Lemma~\ref{lemma:conditionsonminimaldP6}\ref{conditiondescent} there is a unique surface $S \subset \mathcal{R}$ such that $S_{\LL} = \widetilde{S}.$ By Lemma~\ref{lemma:conditionsonminimaldP6}\ref{conditiondp6} we have that $S$ is a smooth del Pezzo surface of degree~$6$ over $\QQ.$ By Lemma~\ref{lemma:conditionsonminimaldP6}\ref{conditionPic1} we obtain~\mbox{$\rkPic(S)=1$,} and by Lemma~\ref{lemma:conditionsonminimaldP6}\ref{conditionwitoutpoints} the surface $S$ has no $\QQ$-points. By Lemma~\ref{lemma:conditionsonminimaldP6}\ref{conditionfinitesubgroup} we have a subgroup~\mbox{$\mumu_7 \rtimes \mumu_3$} in $\Aut(S),$ such that $ \mumu_3$ acts nontrivially  on $\mumu_7.$ This means that~\mbox{$J(\Aut(S)) \ge 3$}. So by Lemma~\ref{lemma:deg-6-bound} we have~\mbox{$J(\Aut(S)) = 3$}.
\end{example}

We will need the following observations concerning finite groups which act by birational automorphisms
of del Pezzo surfaces of degree~$6$.

\begin{lemma}\label{lemma:dP2-dP6-equimor}
Let $\KK$ be a field of characteristic zero, and let $T$ be a del Pezzo surface of degree $2$ over $\KK$.
Suppose that there exists a birational morphism $\pi\colon T\to S$, where $S$ is a del Pezzo surface of degree $6$ over $\KK$
such that $\rkPic(S)=1$.
Suppose also that $\pi$ is either a blow up of two points of degree $2$, or a blow up of one point of degree $4$.
Let $G$ be a subgroup of $\Aut(T)$ such that the morphism $\pi$ is $G$-equivariant. Then $G$ is either trivial, or isomorphic to $\mumu_2$.
\end{lemma}

\begin{proof}
The birational morphism $\pi\colon T\to S$ is $G$-equivariant, therefore $G$ is isomorphic to a subgroup of~\mbox{$\Aut(S)$}.

Recall from \cite[Lemma 6.16]{DI} that there are three types of actions of an element of order $2$ on a del Pezzo surface of degree $2$ over $\bar{\KK}$,
up to a change of coordinates in the weighted projective space $\mathbb{P}(1:1:1:2)$ where such a surface is naturally embedded.
\begin{center}
\begin{tabular}{|c|c|c|}
\hline
Type & Equation & Action \\
\hline
$0$ & $L_4(x,y,z) + t^2 = 0$ & $\left[ x : y : z : -t \right]$ \\
\hline
$1$ & $L_4(x,y) + L_2(x,y)z^2 + z^4 + t^2 = 0$ & $\left[ x : y : -z : t \right]$ \\
\hline
$2$ & $L_4(x,y) + L_2(x,y)z^2 + z^4 + t^2 = 0$ & $\left[ x : y : -z : -t \right]$ \\
\hline
\end{tabular}
\end{center}

The element of type $0$ is the Galois involution of the anticanonical double cover, and its fixed locus is a curve of genus $3$. The fixed locus of an element of type $1$ consists of an elliptic curve and two isolated fixed points. The fixed locus of an element of type $2$ consists of four isolated points.

Let $g_2 \in G$ be an element of order $2$. Then $g_2$ acts on $T$ and on $S$, and the morphism~\mbox{$\pi\colon T\to S$} is $g_2$-equivariant. Moreover, we can apply $g_2$-equivariant Minimal Model Program to $S_{\bar{\KK}}$, and obtain a $g_2$-equivariant morphism $S_{\bar{\KK}} \to R_{\bar{\KK}}$, where $R_{\bar{\KK}}$ is isomorphic to~\mbox{$\PP^1_{\bar{\KK}} \times \PP^1_{\bar{\KK}}$} or to $\PP^2_{\bar{\KK}}$. The morphism $T_{\bar{\KK}} \to R_{\bar{\KK}}$ is a contraction of $6$ or $7$ disjoint $(-1)$-curves. Therefore if $g_2$ pointwise fixes a curve of positive genus on $T_{\bar{\KK}}$, then $g_2$ also pointwise fixes a curve of positive genus on $R_{\bar{\KK}}$. But an automorphism of order~$2$ cannot pointwise fix any curve of positive genus on $\PP^1_{\bar{\KK}} \times \PP^1_{\bar{\KK}}$ or $\PP^2_{\bar{\KK}}$. Thus the action of~$g_2$ on~$T_{\bar{\KK}}$ cannot have type~$0$ or~ $1$, and hence has type $2$.

We see that the fixed locus of $g_2$ on $T_{\bar{\KK}}$ consists of four isolated points. So $g_2$ has only isolated fixed points on $S_{\bar{\KK}}$ and $R_{\bar{\KK}}$. Any element of order $2$ acting on $\mathbb{P}^2_{\bar{\KK}}$ has a pointwise fixed line. Thus $R_{\bar{\KK}} \cong \PP^1_{\bar{\KK}} \times \PP^1_{\bar{\KK}}$.

If $g_2$ swaps the projections of~\mbox{$\PP^1_{\bar{\KK}} \times \PP^1_{\bar{\KK}}$} on the factors, then every fiber of each of the projections contains a unique fixed point of $g_2$, so that the fixed locus of $g_2$ is a divisor of bidegree $(1,1)$.
If $g_2$ preserves the projections of~\mbox{$\PP^1_{\bar{\KK}} \times \PP^1_{\bar{\KK}}$} on the factors then it either trivially acts on one $\PP^1_{\bar{\KK}}$ and faithfully acts on the other $\PP^1_{\bar{\KK}}$, or faithfully acts on both factors. In the former case $g_2$ pointwise fixes two fibres of the projection on $\PP^1_{\bar{\KK}}$ on which~$g_2$ acts faithfully. In the latter case the fixed locus of $g_2$ consists of four isolated points.

The morphism $\tau \colon S_{\bar{\KK}} \to R_{\bar{\KK}}$ is a blowup of a $g_2$-invariant pair of points. Note that for any variety $V$ any element $g \in \Aut(V)$ of order $2$ acts on the tangent space of $V$ at an isolated smooth $g$-fixed point $p$ as multiplication by $-1$. Therefore if $\widetilde{V} \to V$ is the blowup of $V$ at $p$, then $g$ trivially acts on the exceptional divisor of this blowup. Thus if~$\tau$ is a blowup of a pair of $g_2$-fixed points, then both components of the exceptional divisor of~$\tau$ are pointwise
fixed by $g_2$. Therefore, in our case $\tau$ must be a blowup of a pair of points swapped by $g_2$. Moreover, for each projection $R_{\bar{\KK}} \to \PP^1_{\bar{\KK}}$ the element $g_2$ swaps the fibers of the projection passing through the points blown up by $\tau$.
Thus~$g_2$ acts on the hexagon~$\mathcal{H}$ of $(-1)$-curves on $S_{\bar{\KK}}$ as a central symmetry.

Recall that $\Aut(S_{\bar{\KK}}) \cong (\bar{\KK}^*)^2 \rtimes \DD_{12}$. The group $(\bar{\KK}^*)^2$ acts freely on the open set~\mbox{$U = S_{\bar{\KK}} \setminus \mathcal{H}$}, and $\DD_{12}$ acts by automorphisms of the hexagon $\mathcal{H}$. Note that the $G$-equivariant morphism $T_{\bar{\KK}} \to S_{\bar{\KK}}$ is the blowup of $S_{\bar{\KK}}$ at four points lying in $U$. Therefore, the order of the group~\mbox{$G \cap (\bar{\KK}^*)^2$} divides $4$. But elements of $(\bar{\KK}^*)^2$ preserve each $(-1)$-curve from~$\mathcal{H}$, hence~\mbox{$G \cap (\bar{\KK}^*)^2$} cannot contain an element of order $2$. Thus the group~\mbox{$G \cap (\bar{\KK}^*)^2$} is trivial, and $G$ is a subgroup of $\DD_{12}$. In particular, $G$ is generated by elements of order~$2$ and~$3$.

If $G$ contains an element $g_3$ of order $3$, then all four points of the blowup~\mbox{$T_{\bar{\KK}} \to S_{\bar{\KK}}$} are fixed by $g_3$. Indeed, these points either lie in one $\Gal(\bar{\KK} / \KK)$-orbit, or lie in two $\Gal(\bar{\KK} / \KK)$-orbits of length two.
Also, we know that the action of $G$ on these four points commutes with the action of $\Gal(\bar{\KK} / \KK)$. But any element of order $3$ non-trivially acting on the hexagon $\mathcal{H}$ has only three fixed points on~$S_{\bar{\KK}}$ by Lefschetz fixed-point formula, since the trace of the action of such element on $\Pic(S_{\bar{\KK}})$ equals~$1$.
Thus $G$ does not contain elements of order~$3$.
Moreover, recall that any element of order $2$ in $G$ acts on $\mathcal{H}$ as a central symmetry. Therefore $G$ is either trivial, or isomorphic to $\mumu_2$ generated by an element which acts on $\mathcal{H}$ as a central symmetry.
\end{proof}

\begin{lemma}\label{lemma:dP6-regularization}
Let $\KK$ be a field of characteristic zero, and let $T$ be a del Pezzo surface of degree $2$ over $\KK$.
Suppose that there exists a birational morphism $\pi\colon T\to S$, where $S$ is a del Pezzo surface of degree $6$ over $\KK$
such that $\rkPic(S)=1$.
Suppose also that $\pi$ is either a blow up of two points of degree $2$, or a blow up of one point of degree $4$.
Let $G$ be a subgroup of $\Aut(T)$. Then $G$ is either abelian, or isomorphic to a subgroup of the dihedral group~$\DD_{12}$.
\end{lemma}

\begin{proof}
If $\pi$ is a blow up of one point of degree $4$, then $G \cong G'$ or $G \cong \mumu_2 \times G'$, where~\mbox{$G' \subset \Aut(S)$} is a subgroup such that there exists an action of $G'$ on $T$ and a $G'$-equivariant birational morphism $T \to S$ by Lemma~\ref{lemma:dP-regularization}. Moreover, $G'$ is either trivial, or isomorphic to $\mumu_2$ by Lemma \ref{lemma:dP2-dP6-equimor}. Therefore $G$ is either trivial, or isomorphic to $\mumu_2$, or isomorphic to $\mumu_2^2$.

If $\pi$ is a blow up of two points of degree $2$ then one has $\rkPic(T)=3$, and there are six extremal rays that are shown on the following diagram
(see e.g.~\cite[Figure~29]{BFSZ}).
\begin{equation}\label{eq:D12-diagram}
\vcenter{\hbox{
\xymatrix{
& S'   && S''  & \\
& W'' \ar@{->}[u] \ar@{->}[dl] &  W \ar@{->}[ul] \ar@{->}[ur] & W' \ar@{->}[u] \ar@{->}[dr] & \\
S && T \ar@{->}[u] \ar@{->}[ur] \ar@{->}[dr] \ar@{->}[d] \ar@{->}[dl] \ar@{->}[ul]  &&  S  \\
& W' \ar@{->}[ul] \ar@{->}[d]  & W \ar@{->}[dl] \ar@{->}[dr]  & W'' \ar@{->}[ur] \ar@{->}[d]  & \\
& S''  && S'   &
}}}
\end{equation}
Here $S$, $S'$, and $S''$ are del Pezzo surfaces of degree $6$ with Picard rank $1$, while~$W$,~$W'$, and $W''$ are del Pezzo surfaces of degree $4$ with Picard rank $2$.

Let $G_0 \subset G$ be the kernel of the action of $G$ on $\Pic(T)$. Then all morphisms in the diagram are $G_0$-equivariant. Therefore, $G$ fits into an exact sequence
$$
1 \rightarrow G_0 \rightarrow G \rightarrow \DD_{12},
$$
since the quotient group $Q = G / G_0$ faithfully acts on $\Pic(T)$ and the sixtuple of extremal rays.  Thus, $Q$ can be considered as a subgroup of the combinatorial automorphism group
of the Mori cone in $\Pic(T)\otimes \QQ$, or the diagram~\eqref{eq:D12-diagram}, which is isomorphic to~$\DD_{12}$.

Let $\sigma \in \Aut(T)$ be the Galois involution of the anticanonical double cover~\mbox{$T \to \PP^2$} (known as the Geiser involution). This involution lies in the center of $\Aut(T)$, and therefore we can assume that $\sigma \in G$, since otherwise we can replace $G$ by the group generated by~$G$ and $\sigma$, and prove the assertion of the lemma for this larger group.
Note that $\sigma$ acts on the diagram~\eqref{eq:D12-diagram} as the central symmetry; in particular, $\sigma$ is not contained in~$G_0$.
Hence~$Q$ contains a subgroup $\mumu_2$ which is the center of $\DD_{12}$.

If $G_0$ is trivial, then $G\cong Q$ is a subgroup of $\DD_{12}$. Otherwise, by Lemma \ref{lemma:dP2-dP6-equimor} we have~\mbox{$G_0 \cong \mumu_2$}. Note that the group $\DD_{12}$ contains an element $s$ acting on the diagram~\eqref{eq:D12-diagram} as a reflection with respect to the horizontal axis. The element $s$ preserves the morphism~\mbox{$\pi \colon T \to S$}.
If $s$ is contained in $Q$, then the preimage in $G$ of the group generated by $s$ is a group~$G'$ of order~$4$, and the morphism~$\pi$ is $G'$-equivariant. But by Lemma \ref{lemma:dP2-dP6-equimor} it is impossible for groups of order greater than~$2$.

Similarly, we see that $Q$ does not contain elements conjugate to $s$. Moreover, $Q$ does not contain elements conjugate to $\sigma s$, since $\sigma \in Q$. Thus $Q$ does not contain any reflections, so $Q$ is a subgroup of $\mumu_6 \subset \DD_{12}$ acting on the diagram~\eqref{eq:D12-diagram} by rotations. Therefore, $Q$ is isomorphic to $\mumu_2$ or $\mumu_6$, and $G$ has order $4$ or $12$ respectively. Note that all groups of order~$4$ are abelian, while there are three non-abelian groups of order $12$ up to isomorphism: $\DD_{12}$, $\AAA_4$, and $\mumu_3 \rtimes \mumu_4$. The group $\AAA_4$ does not contain normal subgroups isomorphic to~$\mumu_2$, and both quotients $\DD_{12} / \mumu_2$ and~\mbox{$(\mumu_3 \rtimes \mumu_4) / \mumu_2$} are isomorphic to $\SSS_3$, but $Q$ is abelian. Therefore, $G$ is abelian if $G_0$ is non-trivial, and we conclude that $G$ is either abelian, or isomorphic to~a~subgroup of~$\DD_{12}$.
\end{proof}

The next theorem describes birational models of a minimal del Pezzo surface of degree~$6$
which has Picard rank~$1$ and does not have points.

\begin{theorem}[{see \cite[Proposition~6.1]{KY25}}]
\label{theorem:dP6-models}
Let $\KK$ be a field of characteristic zero, and let $S$ be a del Pezzo surface of degree $6$ over $\KK$
such that $S(\KK)=\varnothing$ and~${\rkPic(S)=1}$.
Let $S'$ be a surface birational to $S$.
Assume that $S'$ is either a del Pezzo surface with~\mbox{$\rkPic(S')=1$,} or a surface with a conic bundle structure and $\rkPic(S')=2$.
Then $S'$ is a del Pezzo surface of degree $6$  with $\rkPic(S')=1$.
\end{theorem}

\begin{corollary}
\label{corollary:dP6-models}
Let $\KK$ be a field of characteristic zero, and let $S$ be a del Pezzo surface of degree $6$ over $\KK$
such that $S(\KK)=\varnothing$ and $\rkPic(S)=1$.
Let $T$ be a surface birational to~$S$.
Assume that $T$ is either a del Pezzo surface, or a surface with a conic bundle structure.
Then
\begin{itemize}
\item
either $T$ is a del Pezzo surface of degree $6$ with $\rkPic(T)=1$;

\item
or $T$ is a del Pezzo surface of degree $4$ such that $\rkPic(T)=2$;

\item
or $T$ is a del Pezzo surface of degree $3$ such that $\rkPic(T)=2$;

\item
or $T$ is a del Pezzo surface of degree $2$ such that there exists
a birational morphism~\mbox{$\pi\colon T\to S'$} for some del Pezzo surface $S'$ of degree $6$ with $\rkPic(S')=1$,
and~$\pi$ is either a blow up of two points of degree $2$, or a blow up of one point of degree~$4$.
\end{itemize}
\end{corollary}

\begin{proof}
Consider a minimal model $S'$ of $T$. Thus, $S'$ is either a del Pezzo surface with~\mbox{$\rkPic(S')=1$}, or a surface with a conic bundle structure and $\rkPic(S')=2$.
There exists a birational morphism $\pi\colon T\to S'$, and if $T$ has a conic bundle structure, then we can choose $S'$ which has it as well.
On the other hand, we know from Theorem~\ref{theorem:dP6-models} that~$S'$ is a del Pezzo surface of degree $6$ with $\rkPic(S')=1$ (in particular, $S'$ has no conic bundle structure).
We conclude that $T$ is a del Pezzo surface obtained by several blow ups from~$S'$.

Observe that $S'$ and $T$ have no $\KK$-points by Theorem~\ref{theorem:Lang-Nishimura}.
In particular, the morphism~$\pi$ cannot blow up any $\KK$-points. We also know that the degree of $T$ cannot be equal to $1$ or~$5$, because otherwise $T$
has a $\KK$-point by Theorem~\ref{theorem:dP-with-points}.
This implies that the degree of~$T$ equals $2$, $3$, $4$, or $6$,
and the required assertion follows.
\end{proof}

Now we prove the main result of this section.

\begin{proposition}
\label{proposition:dP6}
Let $\KK$ be a field of characteristic zero, and let $S$ be a del Pezzo surface of degree $6$ over $\KK$
such that $\rkPic(S)=1$.
Suppose that $S(\KK)=\varnothing$. Then $J(\Bir(S))\le 3$.
\end{proposition}

\begin{proof}
Let $G\subset\Bir(S)$ be a finite subgroup. According to Theorem~\ref{theorem:regularization},
there is a surface~$T$ birational to $S$ such that~\mbox{$G\subset \Aut(T)$}, and $T$ is either a del Pezzo surface, or a surface with a conic bundle structure.
Corollary~\ref{corollary:dP6-models} implies that $T$ is a del Pezzo surface of degree
$$
d\in \{2,3,4,6\},
$$
and if $d=6$, then $\rkPic(T)=1$. Moreover, if $d=2$, then there exists
a birational morphism~\mbox{$\pi\colon T\to S'$} for some del Pezzo surface $S'$ of degree $6$ with $\rkPic(S')=1$,
and~$\pi$ is either a blow up of two points of degree $2$, or a blow up of one point of degree $4$.

Note that in each case there are no $\KK$-points on $T$ by Theorem~\ref{theorem:Lang-Nishimura}.
Therefore, the group~$G$ is abelian if $d=3$ by Theorem~\ref{theorem:cubics},
one has $J(G)\le 2$ if $d=4$ by Theorem~\ref{theorem:previous}(ii),
and one has $J(G)\le 3$ if $d=6$ by Lemma~\ref{lemma:deg-6-bound}.
If $d=2$, then $G$ is either abelian, or isomorphic to a subgroup of the group~$\DD_{12}$ by Lemma~\ref{lemma:dP6-regularization}.
Hence we have
$$
J(G)\le J(\DD_{12})=2
$$
in this case.
\end{proof}

\section{Conic bundles}
\label{section:CB}

In this section we study Jordan constants for groups acting on conic bundles.

Recall that a subgroup $R$ of a group $G$ is called characteristic if it is preserved by all automorphisms of~$G$.
If $F$ is a subgroup of a group $H$, we denote by $\Aut(H; F)$ the group of all automorphisms of $H$ which
preserve $F$. The following group-theoretic fact was proved in~\cite{ChenShramov-odd}.

\begin{lemma}\label{lemma:group-extension}
Let $\bar{H}$ be a finite cyclic group, and
let a finite group $F$ be either cyclic or dihedral. If $F$ is a dihedral group of order $2n \ge 6$, let $F'\subset F$ denote the characteristic cyclic subgroup of
order $n$. Let $H$ be a group which fits into an exact sequence
$$
1\to F\to H\to \bar{H}\to 1.
$$
If $F$ is cyclic (respectively, dihedral of order at least $6$), suppose that for every element~\mbox{$\alpha\in H$} the element $\alpha^2$
commutes with $F$ (respectively, with $F'$).
Then $H$ contains an abelian subgroup of index at most $4$ preserved by $\Aut(H; F)$.
\end{lemma}

\begin{proof}
Suppose that $F$ is a cyclic group. Then the required assertion is a particular case of~\mbox{\cite[Lemma~6.8]{ChenShramov-odd}}.
A short proof in this case is as follows.
Let $\bar{\alpha}$ be a generator of the cyclic group $\bar{H}$, and let
$\alpha$ be an element of $H$ which projects to $\bar{\alpha}$. Let $A\subset H$ be the group generated by $F$ and $\alpha^2$.
Then $A$ is abelian.
Denote by $\bar{A}$ the image of $A$ in $\bar{H}$. Then the index of $\bar{A}$ in $\bar{H}$, and hence the index of $A$ in $H$,
is at most $2$. Furthermore, $\bar{A}$ is characteristic in $\bar{H}$, which implies that $A$ is preserved by $\Aut(H; F)$.

If $F\cong\mumu_2^2$, then the required assertion is given by~\mbox{\cite[Lemma~6.1]{ChenShramov-odd}}.
Finally, if~\mbox{$F\cong\DD_{2n}$} with $n\ge 3$, then the required assertion is given by~\mbox{\cite[Lemma~6.2]{ChenShramov-odd}}.
\end{proof}

Given a fibration $\phi\colon T\to C$, we say that the action of a group $F\subset\Aut(T)$ is fiberwise with respect to $\phi$, if $F$ preserves every fiber of $\phi$.
The next lemma was proved in~\mbox{\cite[Lemma~5.2]{Serre}}.

\begin{lemma}
\label{lemma:Serre}
Let $\KK$ be a field of characteristic zero, let $\phi\colon T\to C$ be a conic bundle defined over $\KK$,
and let $F\subset\Aut(T)$ be a finite group
whose action is fiberwise with respect to~$\phi$.
Then for every element $\lambda\in F$, and every element $\alpha\in \Aut(T)$
which preserves the fibration $\phi$ and normalizes the cyclic group generated by $\lambda$, the element $\alpha^2$ commutes with~$\lambda$.
\end{lemma}

Now we bound the Jordan constants of groups acting on conic bundles which have singular fibers.

\begin{proposition}
\label{proposition:CB}
Let $\KK$ be a field of characteristic zero, let $T$ be a geometrically rational surface defined over $\KK$,
let $\phi\colon T\to C$ be a conic bundle,
and let $G\subset\Aut(T)$ be a finite group such that $\phi$ is $G$-equivariant.
Suppose that $\phi$ has at least one singular fiber over~$\bar{\KK}$.
Then $J(G)\le 120$.
\end{proposition}

\begin{proof}
We may assume that $\KK$ is algebraically closed. Thus, $T$ is rational, which implies that $C\cong\PP^1$.
There is an exact sequence of groups
$$
1\to F\to G\to \bar{G}\to 1,
$$
where the action of $F$ is fiberwise with respect to $\phi$ (so that $F$ is a subgroup of the automorphism
group of the scheme-theoretic generic fiber of~$\phi$), while $\bar{G}$ acts faithfully
on~$\PP^1$. It follows from the classification of finite groups acting on a projective line
that each of the groups $F$ and $\bar{G}$ is either cyclic, or dihedral, or isomorphic to one of the groups~$\AAA_4$,~$\SSS_4$, or~$\AAA_5$.

The group $F$ preserves every fiber of $\phi$. Let $Z$ be a singular fiber of~$\phi$.
Thus, $Z$ is a union of two copies of $\PP^1$ intersecting at one point $P$,
which has to be fixed by $F$.
Let~$T_P(T)$ be the Zariski tangent space
to the surface $T$ at the point $P$.
There is an embedding
$$
F\hookrightarrow \GL\big(T_P(T)\big)\cong\GL_2(\KK),
$$
see e.g. \cite[\S2.2]{Akhiezer}.
Furthermore, the action of $F$ on $T_P(T)$
either preserves the two lines $L_1, L_2\subset T_P(T)$
tangent to the irreducible components
of $Z$ at $P$, or permutes them.
This means that there is a normal subgroup $R$ in $F$ of index at most $2$
such that~$R$ preserves both lines $L_1$ and $L_2$.
Thus, the group $R$ is abelian, and $F$ is either a cyclic or a dihedral group.

Suppose that $\bar{G}$ is isomorphic to one of the groups $\DD_4\cong\mumu_2^2$,
$\AAA_4$, $\SSS_4$, or~$\AAA_5$. If $F$ is either a cyclic group, or the group $\mumu_2^2$,
then $F$ is a normal abelian subgroup in $G$ of index $|\bar{G}|\le 60$.
On the other hand, if $F\cong\DD_{2n}$ with $n\ge 3$, then
$F$ contains a characteristic cyclic subgroup $F'$ of index $2$. Thus, $F'$ is normal in $G$, and
its index in $G$ equals $2\cdot|\bar{G}|\le 120$.

Therefore, we may assume that $\bar{G}$ is either a cyclic group, or a dihedral group $\DD_{2n}$ with~\mbox{$n\ge 3$}.
Then $\bar{G}$ contains a normal cyclic subgroup $\bar{H}$ of index at most $2$.
Let $H$ be the preimage
of $\bar{H}$ in $G$. Then the index of $H$ in $G$ is at most $2$,
and $H$ fits into an exact sequence
$$
1\to F\to H\to \bar{H}\to 1.
$$
If $F\cong\DD_{2n}$ with $n\ge 3$, then its subgroup $F'$ of index $2$ is characteristic in $F$, and thus
normal in $H$. By Lemma~\ref{lemma:Serre}, for every element $\alpha\in H$ which normalizes the cyclic group
generated by $\lambda$, the element $\alpha^2$ commutes with $\lambda$, where $\lambda$ is an arbitrary element of
$F$ if~$F$ is cyclic, and an arbitrary element of $F'$ if $F\cong\DD_{2n}$ with $n\ge 3$.
Now it follows from Lemma~\ref{lemma:group-extension} that $H$ contains an abelian subgroup $A$
of index at most $4$ which is preserved by~\mbox{$\Aut(H;F)$}. Hence $A$ is normal
in $G$, and its index in $G$ is at most~$8$.
\end{proof}

The following observation is a straightforward consequence of the classification of finite
subgroups of $\GL_2(\KK)$ over a field $\KK$ of characteristic zero.

\begin{lemma}[{cf. \cite[Theorem 1.4]{Hu}}]
\label{lemma:GL2}
Let $\KK$ be a field of characteristic zero. Then~\mbox{$J(\GL_2(\KK))\le 60$}.
\end{lemma}

The following fact concerning del Pezzo surfaces of degree $8$ is well-known, see for instance~\mbox{\cite[Lemma~7.3(i)]{SV}}.

\begin{proposition}
\label{proposition:classification-dP8}
Let $T$ be a del Pezzo surface of degree $8$ over a field $\KK$ such that~$T_{\bar{\KK}}$ is not isomorphic to a blow up of $\PP^2$ at a point.
Suppose that~\mbox{$\rkPic(T)\neq 1$}. Then~\mbox{$T\cong C\times C'$}, where $C$ and $C'$ are conics.
\end{proposition}

For $n\ge 0$, denote $\mathbb{F}_n=\PP_{\PP^1}(\mathcal{O}_{\PP^1}\oplus\mathcal{O}_{\PP^1}(n))$.

\begin{lemma}
\label{lemma:Fn}
Let $\KK$ be an algebraically closed field of characteristic zero. Then for every~\mbox{$n\ge 1$} one has
$J(\Aut(\mathbb{F}_n))=60$.
\end{lemma}

\begin{proof}
By \cite[Theorem 4.10]{DI} for any $n \ge 1$ we have
$$
\Aut(\mathbb{F}_n)\cong (\KK^+)^{n+1}\rtimes \big(\GL_2(\KK) / \mumu_n \big).
$$
So, by Lemma~\ref{lemma:GL2} one has
$$
J(\Aut(\mathbb{F}_n))\le J(\GL_2(\KK) / \mumu_n)\le J(\GL_2(\KK))\le 60.
$$
On the other hand, the group~\mbox{$\GL_2(\KK)$} contains a subgroup isomorphic to the binary icosahedral group~$2.\AAA_5$, and hence the subgroup $\GL_2(\KK) / \mumu_n$ of the group~\mbox{$\Aut(\mathbb{F}_n)$} contains either $2.\AAA_5$ or $\AAA_5$. Since 
$$
J(2.\AAA_5)=J(\AAA_5)=60,
$$
this gives $J(\Aut(\mathbb{F}_n))\ge 60$, 
and the required equality follows.
\end{proof}

\begin{corollary}
\label{corollary:Fn}
Let $\KK$ be a field of characteristic zero, let $T$ be a geometrically rational surface defined over $\KK$,
let $\phi\colon T\to C$ be a conic bundle over a conic $C$,
and let~\mbox{$G\subset\Aut(T)$} be a finite group such that $\phi$ is $G$-equivariant.
Suppose that $\phi$ has no singular fibers over~$\bar{\KK}$, and $T$ is not isomorphic to $C\times C'$, where $C'$ is a conic.
Then $J(G)\le 60$.
\end{corollary}

\begin{proof}
The surface $T_{\bar{\KK}}$ has a conic bundle structure without singular fibers.
Hence $T_{\bar{\KK}}\cong\mathbb{F}_n$ for some $n\ge 0$. Moreover, since
$T$ is not isomorphic to $C\times C'$, where $C'$ is a conic, it follows from Proposition~\ref{proposition:classification-dP8}
that one cannot have $T_{\bar{\KK}}\cong\PP^1\times\PP^1$. In other words,
we have~\mbox{$n\ge 1$}.
Now the assertion follows from Lemma~\ref{lemma:Fn}.
\end{proof}

\section{Birational automorphisms of del Pezzo surfaces of degree $8$}
\label{section:dP8}

In this section we discuss birational models of del Pezzo surfaces of degree $8$,
and estimate Jordan constants of automorphism groups of such surfaces.
The following result was proved in~\cite{ShramovVikulova}.

\begin{lemma}[{\cite[Lemma~5.4]{ShramovVikulova}}]
\label{lemma:deg-8-bound}
Let $\KK$ be a field of characteristic zero, and let $S$ be a del Pezzo surface of degree $8$ over $\KK$
such that $\rkPic(S)=1$. Then $J(\Aut(S))\le 120$.
\end{lemma}

The next example shows that the bound from Lemma~\ref{lemma:deg-8-bound}
is attained on a del Pezzo surface of degree~$8$ with Picard rank~$1$.

\begin{example}[{\cite[Example 5.6]{ShramovVikulova}}]
\label{example:dP8}
Consider the smooth quadric surface $S$ defined by equations
$$
x+y+z+t+w=x^2+y^2+z^2+t^2+w^2=0
$$
in the projective space $\PP^4$ over $\QQ$ with homogeneous coordinates
$x$, $y$, $z$, $t$, and~$w$.
Obviously, $S$ has no $\QQ$-points.
Furthermore, the group $\SSS_5$ acts on $\PP^4$ by permutations of homogeneous coordinates, and preserves the
surface $S$. Thus, we have
$$
J(\Aut(S))\ge J(\SSS_5)=|\SSS_5|=120.
$$
Observe that $\rkPic(S)=1$. Indeed, otherwise
$S$ has two structures of conic bundles defined over~$\QQ$, and a subgroup of $\SSS_5$ of index at most $2$
preserves each of these conic bundles. In other words, the group $\AAA_5$ must act
on a conic defined over $\QQ$, which is impossible, because~$\AAA_5$ has no non-trivial three-dimensional
representations over~$\QQ$.
Therefore, Lemma~\ref{lemma:deg-8-bound} gives~\mbox{$J(\Aut(S))=120$}.
\end{example}

The next theorem describes birational models of a del Pezzo surface of degree~$8$
which has Picard rank~$1$ and does not have points.

\begin{theorem}[{see \cite[Theorem~1.6]{Trepalin-pointless}}]
\label{theorem:dP8-models}
Let $\KK$ be a field of characteristic zero, and let $S$ be a del Pezzo surface of degree $8$ over $\KK$
such that $S(\KK)=\varnothing$ and $\rkPic(S)=1$.
Let $S'$ be a surface birational to~$S$.
Assume that $S'$ is either a del Pezzo surface with~\mbox{$\rkPic(S')=1$,} or a surface with a conic bundle structure and $\rkPic(S')=2$.
Then either $S'\cong S$, or $S'$ is not minimal (i.e. there is a birational morphism $S' \to S''$, such that $S''$ is not isomorphic to $S'$).
\end{theorem}

We will need the following elementary observation concerning finite groups.

\begin{lemma}\label{lemma:product-groups}
Let $\Gamma$ be a group, and let $\Delta=(\Gamma\times\Gamma)\rtimes\mumu_2$, where
the conjugation by the non-trivial element of $\mumu_2$ acts on the product by permuting the factors.
Let $G\subset \Delta$ be a finite subgroup. Then $G$ is isomorphic to a subgroup of either~\mbox{$F\times F'$}, or~$(F\times F)\rtimes\mumu_2$,
where $F$ and $F'$ are finite subgroups of~$\Gamma$.
\end{lemma}

\begin{proof}
Straightforward.
\end{proof}

We conclude this section by computing the Jordan constants for automorphism groups of products of conics. At first we need the following lemma.

\begin{lemma}[see {\cite[Theorem 1.2(b),(c)]{GA13}}]
\label{G_exc}
Let $\KK$ be a field of characteristic zero.
Then there is a unique conic $C_0$ over $\KK$ such that the group $\Aut(C_0)$ contains the subgroup~$\AAA_4$.
This conic is isomorphic to the conic given by equation
\begin{equation}\label{eq:3-squares}
x^2 + y^2 + z^2 = 0
\end{equation}
in $\mathbb{P}^2$, and one also has $\SSS_4\subset\Aut(C_0)$. Moreover,
one has $\AAA_5 \subset \Aut(C_0)$ if and only if~\mbox{${\sqrt{5} \in \KK}$}. In particular, neither $\SSS_4$ nor $\AAA_5$ can act on any conic that is not isomorphic to~$C_0$,
and if~\mbox{$\sqrt{5} \notin \KK$}, then $\AAA_5$ does not act on any conic over $\KK$ at all.
\end{lemma}

Now we can compute the Jordan constants.

\begin{lemma}
\label{lemma:CxC}
Let $\KK$ be a field of characteristic zero, let $C_0$ be the conic given by equation~\eqref{eq:3-squares} in $\mathbb{P}^2$, and let $T=C\times C'$, where $C$ and $C'$ are conics.
The following assertions hold.

\begin{itemize}
\item[(i)] If $C\cong C'\cong C_0$, and $\sqrt{5} \in \KK$, then $J(\Aut(T))=7200$.

\item[(ii)] If  $C \cong C_0$, $C' \ncong C_0$, and $\sqrt{5} \in \KK$, then~\mbox{$J(\Aut(T))\le 120$}.

\item[(iii)] If either $C \ncong C_0$ and
$C' \ncong C_0$, or $\sqrt{5} \notin \KK$, then~\mbox{$J(\Aut(T))\le 72$}.

\item[(iv)] One has $J(G)\le 3600$ for any finite subgroup $G\subset\Aut(T)$ such that~\mbox{$\rkPic(T)^G=2$}.
\end{itemize}
\end{lemma}

\begin{proof}
A finite group acting on a conic over a field of characteristic zero is
either cyclic, or dihedral, or isomorphic to one of the groups
$\AAA_4$, $\SSS_4$, or~$\AAA_5$.
If $C\not\cong C'$, then
$$
\Aut(C\times C')\cong\Aut(C)\times\Aut(C');
$$
if $C\cong C'$, then
$$
\Aut(C\times C')\cong\big(\Aut(C)\times\Aut(C)\big)\rtimes \mumu_2.
$$
Thus, if $C\not\cong C'$, then every finite group $G\subset \Aut(C\times C')$ is
isomorphic to a subgroup of a group~\mbox{$F\times F'$}, where $F$ and $F'$ are either cyclic, or dihedral, or isomorphic to one of the groups
$\AAA_4$, $\SSS_4$, or~$\AAA_5$. If $C\cong C'$, then every finite group $G\subset \Aut(C\times C')$ is
isomorphic to a subgroup of a group~\mbox{$F\times F'$} or a group $(F\times F)\rtimes\mumu_2$, see Lemma~\ref{lemma:product-groups}. Thus, one has~\mbox{$J(G)\le J(F)\times J(F')$}
or
$$
J(G)\le J((F\times F)\rtimes\mumu_2).
$$
Now we observe that the cyclic groups and the group $\DD_4$ are abelian, while the Jordan constant of a dihedral group $\DD_{2n}$ with $n\ge 3$
(respectively, of a group $\AAA_4$, $\SSS_4$, or~$\AAA_5$) is equal to~$2$ (respectively, to $3$, $6$, and $60$).
The Jordan constant of a group~\mbox{$(F\times F)\rtimes\mumu_2$} equals~$2$ (respectively, $8$, $18$, $72$, or $7200$)
when $F$ is a non-trivial cyclic group or the group~$\DD_4$ (respectively, a dihedral group $\DD_{2n}$ with $n\ge 3$,
or a group $\AAA_4$, $\SSS_4$, or~$\AAA_5$). According
to Lemma~\ref{G_exc}, this implies that if $C\cong C'\cong C_0$, then
$J(\Aut(T))$ equals~$7200$ or~$72$, depending on whether $\KK$ contains $\sqrt{5}$ or not;
if~\mbox{$C \cong C_0$} and~\mbox{$C' \ncong C_0$}, 
then~\mbox{$J(\Aut(T))$} is bounded from above by $120$ or by $12$, depending on whether $\KK$ contains $\sqrt{5}$ or not;
if~\mbox{$C \ncong C_0$} and~\mbox{$C' \ncong C_0$}, then $J(\Aut(T))$ is bounded from above by~$8$.
Moreover, if $\rkPic(T)^G=2$, then~$G$ is isomorphic to a subgroup of a group~$F\times F'$, where $F$ and $F'$ are either cyclic, or dihedral, or isomorphic to one of the groups
$\AAA_4$, $\SSS_4$, or~$\AAA_5$, which gives $J(G)\le 3600$.
\end{proof}

\section{Proofs of the main theorems}
\label{section:proof}

In this section we put everything together and complete the proofs of Theorems~\ref{theorem:main} and~\ref{theorem:main-2}.
To do this, we will need the following facts concerning del Pezzo surfaces of degree~$2$.

\begin{theorem}[{see \cite[Theorem~1.6(ii)]{Iskovskikh96}}]
\label{theorem:dP-2-rigid}
Let $\KK$ be a perfect field, and let $S$ be
a del Pezzo surface of degree $2$ or $3$ over $\KK$ with $\rkPic(S)=1$ and~\mbox{$S(\KK)=\varnothing$}. Then
$S$ is not birational to any del Pezzo surface $S'$ with $\rkPic(S')=1$ except for~\mbox{$S'\cong S$}, and
$S$ is not birational to any surface $S'$ with a conic bundle structure such that $\rkPic(S')=2$.
Moreover, one has~\mbox{$\Bir(S)=\Aut(S)$}.
\end{theorem}

\begin{lemma}\label{lemma:dP2-no-PSL}
Let $\KK$ be a field of characteristic zero, and let $T$ be a del Pezzo surface of degree $2$ over $\KK$.
Suppose that
$$
\mathrm{PSL}_2(\mathbf{F}_7)\not\subset\Aut(T).
$$
Then $J(\Aut(T))\le 12$.
\end{lemma}

\begin{proof}
According to \cite[Table 6]{DI} there are $13$ possibilities for $\Aut(T_{\bar{\KK}})$ that are achieved for different families of del Pezzo surfaces of degree $2$. But all of these families except four specialize 
to one of the other families. For the latter four cases 
the group $\Aut(T_{\bar{\KK}})$ is~isomorphic to $\mumu_2 \times \mathrm{PSL}_2(\mathbf{F}_7)$, 
$\mumu_2 \times (\mumu_4^2 \rtimes \SSS_3)$, 
$\mumu_2 \times 4.\AAA_4$, or $\mumu_2 \times \mumu_9$, and in the other cases the group $\Aut(T_{\bar{\KK}})$ is a subgroup of one of the latter four groups.

One has
$$
J(\mumu_2 \times (\mumu_4^2 \rtimes \SSS_3)) = 6, \qquad J(\mumu_2 \times 4.\AAA_4) = 12, \qquad J(\mumu_2 \times \mumu_9) = 1.
$$
Therefore if $J(\Aut(T)) > 12$, then $\Aut(T)$ 
is a subgroup of $\mumu_2 \times \mathrm{PSL}_2(\mathbf{F}_7)$. 

It is known that any maximal subgroup of $\mathrm{PSL}_2(\mathbf{F}_7)$ 
is isomorphic to $\SSS_4$ or $\mumu_7 \rtimes \mumu_3$ 
(see~\mbox{\cite[p. 3]{ATLAS}}). Therefore, if 
$$
\mathrm{PSL}_2(\mathbf{F}_7)\not\subset\Aut(T),
$$
then $\Aut(T)$ is a subgroup of $\mumu_2 \times \SSS_4$ or $\mumu_2 \times (\mumu_7 \rtimes \mumu_3)$. One has
$$
J(\mumu_2 \times \SSS_4) = 6, \qquad J(\mumu_2 \times (\mumu_7 \rtimes \mumu_3)) = 3.
$$
Thus $J(\Aut(T)) \leqslant 6$ in this case, and so in 
any case such that $\mathrm{PSL}_2(\mathbf{F}_7)\not\subset\Aut(T)$ 
one has~\mbox{$J(\Aut(T)) \leqslant 12$}.  
\end{proof}

\begin{lemma}\label{lemma:dP2-PSL}
Let $\KK$ be a field of characteristic zero, and let $T$ be a del Pezzo surface of degree $2$ over $\KK$.
Suppose that $\mathrm{PSL}_2(\mathbf{F}_7)\subset \Aut(T)$.
Then either $T$ is rational, or~\mbox{$\rkPic(T)=1$}.
\end{lemma}

\begin{proof}
The action of $\mathrm{PSL}_2(\mathbf{F}_7)$ on the Picard group of $T_{\bar{\KK}}$ gives its embedding into the Weyl group
$$
\iota\colon \mathrm{PSL}_2(\mathbf{F}_7)\hookrightarrow W(\mathrm{E}_7),
$$
see e.g.~\mbox{\cite[Corollary~8.2.40]{Dolgachev}}.
Denote by $\Gamma$ the image of the Galois group in~$W(\mathrm{E}_7)$ given by its action on the Picard group.
Then $\Gamma$ commutes with~\mbox{$\iota(\mathrm{PSL}_2(\mathbf{F}_7))$}.

Note that the group~\mbox{$\iota(\mathrm{PSL}_2(\mathbf{F}_7))$} contains an element of order $7$.
There is only one conjugacy class of elements of order $7$ in $W(\mathrm{E}_7)$ that is denoted by~$\mathrm{A}_6$ in~\mbox{\cite[Table~10]{Carter}}. This class consists of $2^9 \cdot 3^4 \cdot 5$ elements (see the last column of~\mbox{\cite[Table~10]{Carter}}), while
$$
|W(\mathrm{E}_7)| = 2^{10} \cdot 3^4 \cdot 5 \cdot 7.
$$
Therefore, the centralizer of an element $g \in W(\mathrm{E}_7)$ of order $7$ has order~$14$. Moreover, this centralizer is isomorphic to a group $\mumu_{14}$ generated by $g$ and a unique element $\gamma$ of order $2$ from the conjugacy class denoted by~$\mathrm{A}_1^7$ in~\mbox{\cite[Table~10]{Carter}}.

Note that the element $\gamma$ is the unique non-trivial element in the center $Z\cong\mumu_2$ of~$W(\mathrm{E}_7)$, since only two conjugacy classes $\varnothing$ and~$\mathrm{A}_1^7$ in $W(\mathrm{E}_7)$ consist of one element (see the last column of~\mbox{\cite[Table~10]{Carter}}). The centralizer of $\iota(\mathrm{PSL}_2(\mathbf{F}_7))$ in $W(\mathrm{E}_7)$ is contained in the centralizer of an element $g \in \iota(\mathrm{PSL}_2(\mathbf{F}_7))$ of order $7$, and does not contain $g$, since the center of $\iota(\mathrm{PSL}_2(\mathbf{F}_7))$ is trivial. Therefore the centralizer of $\iota(\mathrm{PSL}_2(\mathbf{F}_7))$ in $W(\mathrm{E}_7)$ coincides with $Z$.

The group $\Gamma$ is a subgroup of the centralizer of $\iota(\mathrm{PSL}_2(\mathbf{F}_7))$ in $W(\mathrm{E}_7)$.
This means that either $\Gamma$ is a trivial group, or $\Gamma=Z$. If $\Gamma$ is trivial, one has
$$
\Pic(T_{\bar{\KK}})^\Gamma=\Pic(T_{\bar{\KK}}),
$$
which implies that all $(-1)$-curves on $T_{\bar{\KK}}$ are defined over $\KK$. Hence one can contract seven disjoint $(-1)$-curves on $T$ and obtain a Severi--Brauer surface $V$ with~\mbox{$V(\KK) \neq \varnothing$}. Therefore $V \cong \PP^2$ and $T$ is rational.

On the other hand, if $\Gamma=Z$, then
$$
\rkPic(T)=\rkPic(T_{\bar{\KK}})^\Gamma = \operatorname{dim} (\operatorname{Pic}(T_{\bar{\KK}}) \otimes \mathbb{C})^\Gamma =1,
$$
since the notation~$\mathrm{A}_1^7$ for the generator $\gamma$ of $Z$ means that $\gamma$ acts on the $8$-dimensional vector space $\operatorname{Pic}(T_{\bar{\KK}}) \otimes \CC$ with seven eigenvalues $-1$ and one eigenvalue~$1$ (see~\mbox{\cite[Proposition~21]{Carter}}).
\end{proof}

Finally, we are able to put everything together and prove the main results of the paper.

\begin{proof}[Proof of Theorem~\ref{theorem:main-2}]
Suppose that $J(\Bir(S))>120$. Then there is a finite subgroup~\mbox{$G \subset \Bir(S)$} such that $J(G)>120$.  We know in advance from Theorem~\ref{theorem:Egor} that~\mbox{$J(G)\le 7200$}, since
$$
G \subset \Bir(S) \subset \Bir(S_{\bar{\KK}}) \cong \Bir(\PP^2_{\bar{\KK}}).
$$

According to Theorem~\ref{theorem:regularization},
there is a surface~$T$ birational to $S$ such that~\mbox{$G\subset \Aut(T)$}, and $T$ is either a del Pezzo surface with $\rkPic(T)^G=1$, or a surface with a $G$-equivariant conic bundle structure.
In the latter case, it follows from Proposition~\ref{proposition:CB} and Corollary~\ref{corollary:Fn} that
$T\cong C\times C'$, where $C$ and $C'$ are conics. On the other hand, if $T\cong C\times C'$, then Lemma~\ref{lemma:CxC} implies that $\sqrt{5}\in\KK$, and both conics $C$ and $C'$ are isomorphic to the conic given by equation~\eqref{eq:3-squares} in $\PP^2$; in this case one has $J(G)\le 3600$, but
$$
J(\Bir(S)) = J(\Aut(T)) = 7200.
$$

Thus, we may assume that $T$ is a del Pezzo surface with $\rkPic(T)^G=1$; denote its degree by $d$.
We know from Theorem~\ref{theorem:Lang-Nishimura} that $T$ has no $\KK$-points.
Therefore,
$$
d \in\{2,3,4,6,8,9\}
$$
by Theorem~\ref{theorem:dP-with-points}. Moreover, if $d \in\{3,4,6,9\}$ then
we have $J(G)\le 4$ by Theorems~\ref{theorem:SB},~\ref{theorem:cubics}, and~\ref{theorem:previous}(ii),(iii). It remains to consider the cases $d = 8$ and $d = 2$.

Suppose that $d=8$. Note that $T_{\bar{\KK}} \cong \mathbb{P}^1 \times \mathbb{P}^1$ by Theorem~\ref{theorem:dP-with-points}.
If~\mbox{$\rkPic(T)=1$}, then~\mbox{$J(G)\le 120$} by Lemma~\ref{lemma:deg-8-bound}.
If $\rkPic(T)=2$, then $T\cong C\times C'$, where~$C$ and~$C'$ are conics, see Proposition~\ref{proposition:classification-dP8}. Again, Lemma~\ref{lemma:CxC} implies that
$\sqrt{5}\in \KK$, and both conics~$C$ and~$C'$ are isomorphic to the conic given by equation~\eqref{eq:3-squares} in $\PP^2$;
in this case we know that the value~$7200$ is attained as the Jordan constant of an appropriate subgroup in~\mbox{$\Aut(T)$}.
Also, the group $\AAA_5$ acts on $C$ by Lemma~\ref{G_exc}.

Now suppose that $d=2$.
Then $J(\Aut(T))\le 168$, and this bound is attained, see Theorem~\ref{theorem:previous}(i).
Since $J(G)>120$ by assumption, Lemma~\ref{lemma:dP2-no-PSL} gives
$$
\mathrm{PSL}_2(\mathbf{F}_7)\subset\Aut(T),
$$
and, therefore,
$$
J(\Aut(T))=J(\mathrm{PSL}_2(\mathbf{F}_7))=168.
$$
Next, Lemma~\ref{lemma:dP2-PSL} implies that $\rkPic(T)=1$, since $T(\KK) = \varnothing$.
Hence $T$ is not birational to a product of conics by Theorem~\ref{theorem:dP-2-rigid}.
This implies that for any finite subgroup 
$$
G'\subset\Bir(S)\cong\Bir(T)
$$
one has either $J(G')\le 120$, or $J(G')=168$,
which completes the proofs of the required assertions.
\end{proof}

\begin{proof}[Proof of Theorem~\ref{theorem:main}]
If $d=2$ or $3$, then $\Bir(S)=\Aut(S)$ by Theorem~\ref{theorem:dP-2-rigid},
and the required assertion is given by Theorems~\ref{theorem:previous}(i) and~\ref{theorem:cubics}, respectively.
For $d=4$ and~$6$, the upper bounds for the Jordan constants are given by Propositions~\ref{proposition:dP4} and~\ref{proposition:dP6}, respectively; these bounds are attained over suitable fields by Examples~\ref{example:dP4} and~\ref{example:dP6}.

Now suppose that $d=8$. It follows from Theorem~\ref{theorem:dP8-models}
that $S$ is not birational to a product of conics, since a product of two conics is a minimal surface
not isomorphic to~$S$.
Furthermore, it follows from Theorem~\ref{theorem:dP-2-rigid}
that $S$ is not birational to a del Pezzo surface of degree~$2$ and Picard rank~$1$.
Therefore, Theorem~\ref{theorem:main-2} gives an upper bound~\mbox{$J(\Bir(S))\le 120$}.
This bound is attained by Example~\ref{example:dP8}.
\end{proof}

\end{document}